\documentclass[11.5pt,leqno]{amsart}
\usepackage[utf8]{inputenc}
\usepackage{mathtools}
\usepackage{ytableau}
\usepackage{amsmath,amssymb}
\usepackage{mathrsfs}
\usepackage{tikz}
\usetikzlibrary{decorations.pathreplacing}
\usepackage{wrapfig}
\usepackage{lscape}
\usepackage{rotating}
\usepackage{epstopdf}
\usepackage[colorlinks,linkcolor=blue]{hyperref}
\usepackage{lipsum}
\usepackage{emptypage}

\title[On rack and quandle quantum algebras ]
{Rack and Quandle Quantum Algebras: Associated Bialgebras and Current Algebras}
\author[Anastasia Doikou]{Anastasia Doikou}

\address[Anastasia Doikou] {Department of Mathematics, Heriot-Watt University,
Edinburgh EH14 4AS $\&$ Maxwell Institute for Mathematical Sciences, Edinburgh EH8 9BT, UK}
\email{a.doikou@hw.ac.uk}

  \usepackage{latexsym} 
  \usepackage[all]{xy}
  \usepackage{amsfonts} 
  \usepackage{amsthm} 
  \usepackage{amsmath} 
  \usepackage{amssymb}
  \usepackage{pifont}  
  \usepackage{enumerate}
  \usepackage{dcolumn}
  \usepackage{comment}
  \usepackage{hyperref}  
\usepackage[english]{babel}
  \usepackage{amsfonts} 
\usepackage[utf8]{inputenc}
\usepackage{graphicx}
\usepackage{subcaption}
\usepackage[colorinlistoftodos]{todonotes}
\usepackage{indentfirst}
\usepackage{pifont}  
  \usepackage{enumerate}
  \usepackage{dcolumn}
  \usepackage{comment}
\usepackage[capitalise]{cleveref}
  \usepackage[capitalise]{cleveref}
\usepackage{multirow}
\usepackage{tikz}
\usetikzlibrary{automata, positioning, arrows}

\usetikzlibrary{trees,arrows}

 \newcolumntype{2}{D{.}{}{2.0}}
  \xyoption{2cell}

\DeclareMathOperator{\EEnd}{End}
\newcommand{\hiddenpower}[2] { \ifnum \numexpr#2=1 #1 \else #1^#2 \fi }
\numberwithin{equation}{section}

\def\be{\begin{equation}}
\def\ee{\end{equation}}
\def\ba{\begin{eqnarray}}
\def\ea{\end{eqnarray}}

\newcommand{\tri}{\triangleright}

\newcommand{\cal}{\mathcal}
\newcommand{\End}{\mathrm{End}}

\usepackage{xparse}
\ExplSyntaxOn
\newcounter{diff_order}
\newcounter{diff_power}

\newcommand{\rawdiff}[3]
{
	\setcounter{diff_order}{0}
	\clist_map_inline:nn{#3}{\stepcounter{diff_order}}
	
	\frac{\hiddenpower{#1}{\thediff_order} #2}
	{
		\def\old_var{DefaultValue}
		\setcounter{diff_power}{0}
		
		\clist_map_inline:nn{#3}
		{
			\def\new_var{##1}
			\ifnum \thediff_power=0
				\stepcounter{diff_power}
			\else
				\tl_if_eq:NNTF \new_var \old_var
				{\stepcounter{diff_power}}
				{
					#1 \hiddenpower{\old_var}{\thediff_power}
					\setcounter{diff_power}{1}
				}
			\fi

			\def\old_var{##1}
		}
		
		#1 \hiddenpower{\old_var}{\thediff_power}
	}
}
\def\Label#1{\label{#1}\ifmmode\llap{[#1] }\else 
  \marginpar{\smash{\hbox{\tiny [#1]}}}\fi} 
  \def\Label{\label} 

\ExplSyntaxOff

\newlength{\bibitemsep}
\newlength{\bibparskip}
\let\oldthebibliography\thebibliography
\renewcommand\thebibliography[1]{%
  \oldthebibliography{#1}%
  \setlength{\parskip}{\bibitemsep}%
  \setlength{\itemsep}{\bibparskip}%
}

\newtheorem{thm}{Theorem}[section]
\newtheorem{lemma}[thm]{Lemma}
\newtheorem{cor}[thm]{Corollary}
\newtheorem{pro}[thm]{Proposition}
\newtheorem{defn}[thm]{Definition}

\newtheorem{rem}[thm]{Remark}
\newtheorem{exa}[thm]{Example}

\newcommand{\Sym}{\operatorname{Sym}}

\newcommand{\id}{\operatorname{id}}

\newenvironment{wideregion}[1][0mm]
    {\vspace{#1}\list{}{\leftmargin-2cm\rightmargin\leftmargin}\item\relax}
    {\endlist}

\newenvironment{widegather }{\wideregion[-9mm]Gather}{\endgather\endwideregion}

\begin{document}
\tikzstyle{level 1}=[level distance=22mm, sibling distance=50mm]
\tikzstyle{level 2}=[level distance=22mm, sibling distance=22mm]
\tikzstyle{level 3}=[level distance=20mm]






 



 \begin{abstract} 
We introduce new bialgebraic structures on rack and quandle algebras and investigate their associated Yang–Baxter symmetries. Specifically, we construct a quasi-coassociative binary coproduct with an explicit associator satisfying the pentagon identity, and a distinct coassociative coproduct compatible with the universal $R$-matrix. For core quandles of abelian groups, the underlying abelian heap structure yields a non-counital ternary bialgebra and associated global braid symmetries. In fact, we show that the core quandle is the only rack structure on a given finite abelian group for which the universal $R$-matrix intertwines the associated heap coproduct. The Faddeev-Reshetikhin-Takhtajan (FRT) formulation for general rack quantum algebras and its extension to the associated current algebras are also presented. By Baxterizing the non-involutive cubic dihedral quandle braid solution, we derive the spectral FRT presentation of the quantum current algebra, which we call the general dihedral quantum current algebra. We further show that for a suitable choice of zero modes the full dihedral quantum current algebra admits a non-counital ternary bialgebra structure extending that of the underlying dihedral quantum algebra.  

\end{abstract}
\maketitle



\section{Introduction} 
\noindent 
Racks and quandles \cite{Rev3, Rev2} connect self-distributive algebraic structures \cite{Deho, Jo82, Rev1, Matv} with specific classes of solutions of the set-theoretic braid and Yang–Baxter equations \cite{Drin, Eti}. 
In previous work \cite{DoRySt}, rack and quandle (quantum) algebras were introduced, together with their associated universal $R$-matrices and Hopf algebra structures. In the present study, we further develop these ideas by introducing novel non-counital quasi-bialgebras and non-counital ternary bialgebras and investigating their associated Yang–Baxter symmetries. Some of our results are generic, whereas others pertain specifically to the core quandles of abelian groups. 
We further construct the quantum current algebra by focusing exclusively on the cubic dihedral quandle, establishing a Hopf structure on its negative current subalgebra and a ternary bialgebra structure on the full current algebra. For this purpose, we use the FRT formulation \cite{FRT}, also known as the RTT presentation of quantum algebras, which is a systematic framework for the derivation of a quantum algebra from a spectral-parameter-dependent solution of the Yang–Baxter equation. Such solutions may be obtained from solutions of the braid equation via the Baxterization procedure \cite{Jones, links}. The braid solution considered here is of non-Hecke type and, in particular, of order three. The FRT formulation provides the central framework for our investigation of the algebraic and coalgebraic structures associated with rack-type braids and their spectral generalizations. The FRT construction for non-spectral rack-type braids was studied in \cite{Farin} in connection with Nichols algebras and pointed Hopf algebras \cite{Andru}.

The key contributions of the present work are the construction of various coalgebraic structures emerging naturally from the underlying set-theoretic operations and more importantly their extension to the current setting. Specifically, self-distributivity yields a quasi-coassociative binary coproduct with an explicit associator satisfying the pentagon identity. For core quandles of abelian groups, a ternary (heap) operation leads to a ternary coproduct satisfying ternary coassociativity and ensuring global braid symmetries. This ternary structure extends to the full  dihedral quantum current algebra, revealing a connection between the heap operation and the spectral RTT construction. Together, these results develop the programme initiated in \cite{DoRySt} and establish the foundations for a systematic theory of rack and quandle quantum algebras. The explicit coproducts, associator and symmetry relations provide starting points for further investigations of tensor representations and quantum integrable systems associated with non-involutive (non-Hecke) braid solutions (see also \cite{Finch1, Finch2, Doikoubraid}).

The paper is organized as follows. Section 2 reviews racks and quandles, their braid representations, and the associated quantum algebras, universal $R$-matrices and Hopf algebra structures \cite{DoRySt}. In Section 3, we introduce a rack-type coproduct defining a non-counital quasi-bialgebra and a distinct coassociative coproduct satisfying an intertwining relation with the quandle $R$-matrix. We then establish a non-counital ternary bialgebra structure for abelian core quandles and derive its associated intertwining relations and global braid symmetries on odd tensor powers. The FRT construction for general rack quantum algebras is also presented and the associated Hopf algebraic structure is studied. The main results in this section are summarized in Theorems \ref{binaryhom} and \ref{gamma}. In Section 4, we employ the Baxterized cubic dihedral quandle braid solution and the FRT formalism \cite{FRT} to construct the corresponding quantum current algebra. 
We first identify the general dihedral quandle current algebra and the associated Hopf algebra structure.
We then focus on a special ``diagonal''-type case and  derive the defining relations of the positive and negative current sectors, as well as their mixed relations, and recover the underlying dihedral quandle algebra by imposing suitable relations on the zero modes. Finally, we establish a Hopf algebra structure on the negative current subalgebra and extend the heap-induced ternary coproduct to the full current algebra. The interesting feature is that the abelian heap structure underlying the dihedral quandle extends beyond the zero modes, giving rise to a ternary coproduct on the full spectral quantum current algebra.  The key findings of this section are presented in Proposition \ref{hopf0},  Theorems \ref{thaffine}, \ref{A+} and Corollary \ref{inte}.

\section{Preliminaries}
\noindent We provide a brief review of the set-theoretic braid and Yang-Baxter equations as well as of self-distributive algebraic structures such as shelves, racks and quandles, their corresponding rack and quandle algebras and the associated bialgebra structures introduced in \cite{DoRySt}. 

Before our brief review of self-distributive structures and their associated quantum algebras we recall the notions of the set-theoretic braid and Yang-Baxter equations. 
Following \cite{Drin}, given a set $X$, a map $r:X\times X\to X\times X$ is said 
to be a \emph{set-theoretic solution of the Yang-Baxter equation}, if $r$ satisfies the \emph{braid identity}
\begin{equation}\label{eq:braid}
\left(r\times\id_X\right)
\left(\id_X\times r\right)
\left(r\times\id_X\right)
= 
\left(\id_X\times r\right)
\left(r\times\id_X\right)
\left(\id_X\times r\right).
\end{equation}
We call such a map $r$ simply a \emph{solution} and write $\left(X,r\right)$ to 
denote a solution $r$ on a set $X$. Besides, if we write $r\left(a,b\right) = \left(\sigma_a\left(b\right), 
\tau_b\left(a\right)\right)$, with $\sigma_a, \tau_a$ maps from $X$ into itself,  then $r$ is said to 
be \emph{left non-degenerate} if $\sigma_a\in \Sym_X$, for every $a\in X$, \emph{right non-degenerate} 
if $\tau_a\in \Sym_X$,  for every $a\in X$, and \emph{non-degenerate} if $r$ is both left and right non-degenerate.
Furthermore, if $r$ is a solution such that $r^2=\id_{X\times X}$, then $r$ is said to be \emph{involutive}. \\
It is also worth recalling the connection between the set-theoretic braid equation (\ref{eq:braid}) 
and the set-theoretic Yang-Baxter equation. We  introduce the map $R: X\times X\rightarrow X\times X,$ such that $R =  r\pi,$ 
where $\pi: X\times X\rightarrow X\times X$ 
is the flip map: $\pi(x,y) = (y,x).$ Hence, $R(y,x) =( \sigma_x(y), \tau_y(x)),$ and it satisfies the set-theoretic Yang-Baxter equation:
\begin{equation}
R_{12}\ R_{13}\  R_{23} =R_{23}\ R_{13}\ R_{12},  \label{YBE}
\end{equation} 
where we denote $R_{12}(y,x,w) = (\sigma_x(y), \tau_y(x),w),$ $R_{23}(w,y,x) = (w, \sigma_x(y), \tau_y(x))$ 
and \\  $R_{13}(y,w,x) = (\sigma_x(y), w,\tau_y(x)).$

\begin{rem} \label{rem1} {\bf (Linearization.)}
Via the linearization process we will be able to express the maps $ r: X \times X \to X \times X$ as $n^2 \times n^2$ matrices $ r \in \mbox{End}({\mathbb  C}X^{\otimes 2})$ (we slightly abuse the notation and use the same symbol $ r$ for the matrices). Specifically, consider $V= \mathbb{C}^n$ ($n$ is the cardinality of $X$). 
Let  ${\mathbb B} = \{\hat e_a\}_{a\in X}$ be the canonical basis of ${\mathbb C}^n$ and ${\mathbb B}^* = \{\hat e^*_a\}_{a\in X}$ 
be the dual basis: $\hat e_a^* \hat e_b= \delta_{a,b },$ also  $e_{a,b} := \hat e_a  \hat e_b^*.$ 
Then any set-theoretic solution of the quantum braid equation 
\begin{equation}\label{qbraid}
\left(r\otimes1_n\right)
\left(1_n\otimes r\right)
\left(r\otimes1_n\right)
= 
\left(1_n\otimes r\right)
\left(r\otimes1_n\right)
\left(1_n\otimes r\right) 
\end{equation}
is expressed as an $n^2 \times n^2$ matrix
$r = \underset{a,b \in X}{\sum} e_{\sigma_{a}(b),a} \otimes e_{\tau_{b}(a),b}
$ and $r(\hat e_a\otimes \hat e_b) = \hat e_{\sigma_a(b)} \otimes \hat e_{\tau_b(a)},$ ($1_n$ is the $n$-dimensional identity matrix).
\end{rem}

\subsection{Self-distributive structures and braid representations}
Self-distributive structures such as shelves, racks $\&$ quandles \cite{Jo82, Matv, Deho} 
satisfy axioms analogous to the Reidemeister moves used to manipulate knot diagrams and are associated with link invariants (see also biracks, biquandles). For recent reviews on self-distributive structures the interested reader is referred to \cite{Doikoutw, Rev1, Rev2, Rev3}. 

\begin{defn}
    Let $X$ be a non-empty set and\, $\triangleright$\, a binary operation on $X$. Then, the pair $\left(X,\,\triangleright\right)$ 
is said to be a \emph{left shelf} if\, $\triangleright$\, is left self-distributive, namely, the identity
    \begin{equation}\label{eq:shelf}
        a\triangleright\left(b\triangleright c\right)
        = \left(a\triangleright b\right)\triangleright\left(a\triangleright c\right) 
    \end{equation}
    is satisfied, for all $a,b,c\in X$. Moreover, a left shelf $\left(X,\,\triangleright\right)$ is called 
    \begin{enumerate}
        \item  a \emph{left spindle} if $a\triangleright a = a$, for all $a\in X$;
        \item  a \emph{left rack} if $\left(X,\,\triangleright\right)$ is a \emph{left quasigroup}, i.e., the maps $L_a:X\to X$ defined by $L_a\left(b\right):= a\triangleright b$, 
        for all $b\in X$, are bijective, for every $a\in X$.
        \item a \emph{quandle} if $\left(X,\,\triangleright\right)$ is both a left spindle and a left rack.
    \end{enumerate}
\end{defn}

We are mostly interested in racks and quandles here, given that we always require invertible solutions of
the Yang-Baxter equation. We provide below some fundamental known cases of quandles and racks (see also \cite{Rev1, Rev2, Rev3}):
\begin{enumerate}[{(a)}]
   \item {{\bf Conjugate quandle.} }
   Let {$(X, \cdot,e)$} be a group and define $\triangleright: X \times X \to X,$ 
such that {$a\triangleright b =a^{-1} \cdot b \cdot a.$} Then $(X, \triangleright)$ is a quandle.    
    
    \item {\bf Core quandle.} Let {$(X, \cdot,e)$} be a group and $\triangleright: X \times X \to X,$ 
such that {$a\triangleright b =a \cdot b^{-1} \cdot a.$} Then $(X, \triangleright)$ is a quandle.

\item {\bf Alexander (affine) quandle.} Let $Q$ be a ${\mathbb Z}[t, t^{-1}]$ ring module and 
$\triangleright: Q \times Q \to Q,$ $a\triangleright b = (1-t)a +bt,$ then $(Q, \triangleright)$ is a quandle. 

    \item {\bf Rack, but not quandle.} Let $(G,\cdot,e)$ be a group and define 
    $\triangleright: G \times G \to G,$ such that $a\triangleright b = b\cdot a^{-1} \cdot x \cdot a,$ 
    where $x\in G$ ($x\neq e$) is fixed. Then $(G, \triangleright)$ is a rack, but not a quandle.   \end{enumerate}

We also present below a concrete example of a finite quandle on which we will focus later in the manuscript:
\begin{exa}  \label{exx}

$ $
{\bf The dihedral quandle.}
     Let $i,j \in X = {\mathbb Z}_n$ and define $\triangleright: X \times X \to X,$ such that $i\triangleright j = 2i -j$ $\pmod n,$ then  $(X, \triangleright)$ is a quandle.  This is a core quandle with an abelian group. In the special case $n=3,$ we call the corresponding quandle the cubic dihedral quandle.
\end{exa}

We recall now a fundamental statement regarding shelves and solutions of the set-theoretic Yang-Baxter equation.
\begin{pro} \label{shelf2}
We define 
the binary operation $\triangleright:  X \times X \to X,$ $(a,b) \mapsto a \triangleright b.$ 
Then $r: X \times X \to X \times X$, such that for all $a,b \in X, $  $r(a,b) = (b, b \triangleright a)$ 
is a solution of the set-theoretic braid equation if and only if $(X, \triangleright)$ is a shelf.
\end{pro}
\begin{proof} 
The proof is straightforward by direct substitution in the Yang-Baxter equation and comparison between 
LHS and RHS.
\end{proof}
If $r: X \times X \to X \times X$, such that for all $a,b \in X, $  $r(a,b) = (b, b \triangleright a)$ 
is an invertible braid solution then $(X, \triangleright)$ is a rack (or a quandle).

We are interested here in invertible solutions of the braid equation, so we are focusing on rack solutions.
We note that the inverse of $r$ above is $r^{-1}: X \times X \to X \times X,$ 
$r^{-1} (a,b) = (a \triangleright^{-1} b, a),$  such that $a\triangleright(a\triangleright^{-1}b) = a \triangleright^{-1}(a\triangleright b)=b$ for all $a,b \in X.$ Notice also that a different map denoted $r': X\times X \to X\times X,$ such that
$r'(a,b) = (a \triangleright b, a)$ is also a solution of the braid equation.

\subsection{The rack and quandle quantum algebras}

We recall the rack and quandle algebras and the construction of the associated universal 
${\cal R}$-matrix and the corresponding Hopf algebras.
For a more detailed exposition of the proofs presented in this section, the interested reader is referred to \cite{DoRySt}. 


We recall the definitions of the {\it rack} and {\it quandle} algebras introduced in \cite{DoRySt}.
\begin{defn} \label{def1} (Rack algebra)
Let $(X, \triangleright)$ be a  magma such that, for every $a\in X$,  $ L_a:X\to X,$ $ L_a(b)=a\triangleright b, $ is bijective. 
We say that the unital, associative algebra ${\cal A},$ over a field $k$ 
generated by indeterminates ${1_\cal A}$ (the unit element), $~q_a, \ q^{-1}_a,\ h_a\in {\cal A}$ 
and relations, $a,b \in X:$
\begin{eqnarray}
q_a^{-1} q_a= q_a q_a^{-1} = 1_{\cal A},\quad q_a q_b = q_b  q_{b \triangleright a}, \quad  h_a  h_b =\delta_{a, b} h^2_a, \quad q_b  h_{b\triangleright a} = h_a q_b, \label{qualg}
\end{eqnarray}
is a {\it rack} algebra.
\end{defn}
\begin{lemma} \label{lemmac}
Let $c= \underset{a\in X}{\sum} h_a,$ then $c$ is a central element of the rack algebra ${\cal A}$. \end{lemma}
\begin{proof} The proof is direct by means of the definition of the algebra ${\cal A}.$ Unless stated otherwise, we consider here $c=1_{\cal A}$. In fact, if $c=1_{\cal A}$ idempotency follows, i.e. $h_a^2 = h_a.$
\end{proof}

\begin{defn}  \label{qualgd} (Quandle algebra)
A rack algebra is called a quandle algebra if there is a magma $(X, \cdot),$ 
such that for all $a,b \in X,$ $a\cdot : X \to X$ is a bijection and $a\cdot b = b\cdot (b \triangleright a).$
\end{defn}

The following proposition fully justifies the names rack and quandle algebras.
\begin{pro} \label{proro1}
\label{qua1} Let ${\cal A}$ be a rack algebra,
then for all $a,b,c\in X,$ $h _{c \triangleright(b \triangleright a)} =h_{(c \triangleright b) \triangleright ( c\triangleright a)}$. If also  $h_a = h_b \Rightarrow a =b,$ then $c \triangleright (b \triangleright a) = (c \triangleright b)\triangleright (c \triangleright a),$ i.e. $(X, \triangleright)$ is a rack. If ${\cal A}$ is a quandle algebra, then in addition, for all $a\in X,$ $a \triangleright a =a,$ i.e. $(X, \triangleright )$ is a quandle.
\end{pro}
\begin{proof}
The proof is based on the associativity of the algebra (see detailed proof in \cite{DoRySt}).
\end{proof}
We note that although the definitions and the proposition above are valid for any nonempty set we are focusing here on finite sets.

Having defined the rack algebra we next identify the associated universal 
${\cal R}$-matrix (solution of the Yang-Baxter equation).
\begin{pro}  \label{unir}
Let ${\cal A}$ be a rack algebra  and ${\cal R} \in {\cal A} \otimes {\cal A}$ 
be an invertible element, such that ${\cal R} = \sum_{a\in X} h_a \otimes q_a.$
Then ${\cal R}$ satisfies the Yang-Baxter equation
\begin{equation}
{\cal R}_{12} {\cal R}_{13} {\cal R}_{23} = {\cal R}_{23} {\cal R}_{13} {\cal R}_{12},  \nonumber
\end{equation}
where ${\cal R}_{12} = \sum_{a\in X} h_a \otimes q_a \otimes 1_{\cal A}, $ ${\cal R}_{13} = \sum_{a\in X} h_a  
\otimes 1_{\cal A} \otimes q_a,$ and  ${\cal R}_{23} = \sum_{a\in X} 1_{\cal A} \otimes h_a \otimes q_a.$
\end{pro}
\begin{proof}
The proof is straightforward and is given in \cite{DoRySt}.
\end{proof}
\begin{rem} \label{remc}
The universal ${\cal R}$-matrix is invertible, in fact, by Lemma \ref{lemmac},
$\underset{a\in X}{\sum} h_a= 1_{\cal A},$ hence
${\cal R}^{-1} = \sum_{a\in X} h_a \otimes q_a^{-1}.$  In the case where $\underset{a\in X}{\sum }h_a = c$ where $c\in {\cal A}$ is a non-invertible element, the inverse cannot be defined. However we define $\hat {\cal R} = \underset{a\in X}{\sum} h_a \otimes q_a^{-1}$ and $ \hat {\cal R} {\cal R} = {\cal R} \hat {\cal R} = c^2 \otimes 1.$
\end{rem}
\begin{rem} \label{remfu} 
{\bf Fundamental representation:} Let ${\cal A}$ be a rack algebra and $\rho: {\cal A} \to \mbox{End}(\mathbb{C}^n)$ be the map defined by:
$~q_a \mapsto \underset{x\in X}{\sum}  e_{x, a \triangleright x}$ and $~  h_a\mapsto e_{a,a}, $
where $(X, \triangleright)$ is a rack.
Then ${\cal R} \mapsto R:= 
\underset{a,b\in X}{\sum}  e_{b,b} \otimes e_{a, b\triangleright a},$ is the linearized version of a rack solution of the Yang-Baxter equation.
We note that $R$ is invertible, because $a\triangleright: X \to X$ is a bijection for all $a \in X$, then $R^{-1} = \underset{a,b\in X}{\sum} e_{b,b} \otimes e_{b\triangleright a, a}.$ 

Let ${\cal P} = \underset{a,b\in X}{\sum}  e_{a,b} \otimes e_{b,a}$ be the permutation (flip) operator, 
then the solution of the braid equation is the linearized version of a rack solution,
 $ r = {\cal P} R = \underset{a,b\in X}{\sum} e_{a,b} \otimes e_{b, b \triangleright a}.$ 

Note that in the special case where $r$ is involutive, i.e. $ r^2 = \mbox{id},$ $a\triangleright b = b,$ for all $a,b \in X,$
which means that the rack algebra (Definition \ref{def1}) becomes a commutative algebra. In this case, $r = \underset{a,b\in X}{\sum}  e_{a,b} \otimes e_{b,a},$ i.e. $r$ reduces to the permutation operator, whereas $R$ reduces to the identity.
\end{rem}

\begin{thm}\label{basica1}  
Let $(X, \triangleright)$ be a quandle and ${\cal A}$ 
be a quandle algebra (Definition \ref{qualgd}).  Let also
${\cal R}= \sum_{a\in X} h_a \otimes q_a$ and for all $a,b \in X,$  $q_a q_b = q_{a\cdot b}$. 
If $(X, \cdot, e)$ is a group, then 
$({\cal A}, \Delta, \varepsilon, s,  {\cal R})$ is a quasi-triangular Hopf algebra:
\begin{itemize}
\item Coproduct. $\Delta: {\cal A} \to {\cal A} \otimes {\cal A},$
$~\Delta(q_a^{\pm 1}) = q_a^{\pm 1}\otimes q_a^{\pm 1}$
and $\Delta(h_a) = \underset{b,c \in X}{\sum}
h_b \otimes h_c\big |_{b\cdot c = a}.$
\item Counit. $~\varepsilon: {\cal A} \to k,$ $\varepsilon(q_a^{\pm 1}) = 1,$ $~\varepsilon(h_a) =  \delta_{a,e}.$ 
\item Antipode. $~s: {\cal A} \to {\cal A},$ $~s(q_a^{\pm 1}) =q_a^{\mp 1},$ $s(h_a)= h_{a^*},$ where $a^*$ 
is the inverse in $(X, \cdot)$ for all $a \in X.$
\end{itemize}
\end{thm}
\begin{proof} 
The detailed proof is given in \cite{DoRySt}.
\end{proof}

\section{Binary and ternary coproducts for rack and quandle algebras}
\noindent After the brief review of rack and quandle algebras presented in the previous subsection we now introduce  distinct  binary and ternary coproducts that are rack algebra homomorphisms. It turns out then that any rack algebra is equipped with certain (quasi)  bialgebraic structures derived below. By focusing on the abelian core quandle braid we also show that the associated quandle algebra is equipped with a ternary coproduct and thus the algebra is endowed with a non-counital ternary bialgebra structure.

\subsection{Binary coproducts}
We first introduce two distinct binary coproducts. The first one, of the rack type, is not an $R$-matrix intertwiner, whereas the second one is.

Before we present the main theorem in this subsection we give the definition of the non-counital quasi-bialgebra (see also \cite{Drinfeld, Drinfeld3}).
\begin{defn} \label{qbi} A non-counital quasi-bialgebra is a triplet $({\cal A},\Delta,\Phi)$, where ${\cal A}$ is a unital associative algebra, 
$\Delta: {\cal A}\to {\cal A}\otimes {\cal A}$ is a unital algebra homomorphism, and $\Phi\in {\cal A}^{\otimes3}$ is invertible (associator), satisfying:
\begin{enumerate}
\item $(\mathrm{id}\otimes\Delta)\Delta(x)\,\Phi
=
\Phi\,(\Delta\otimes\mathrm{id})\Delta(x),$  $x \in {\cal A}$
(quasi-coassociativity).

\item 
$ (1\otimes\Phi)(\mathrm{id}\otimes\Delta\otimes\mathrm{id})(\Phi)
(\Phi\otimes1)=
(\mathrm{id}\otimes\mathrm{id}\otimes\Delta)(\Phi)
(\Delta\otimes\mathrm{id}\otimes\mathrm{id})(\Phi)
$ (the pentagon identity).
\end{enumerate}
\end{defn}
In the subsequent theorem we introduce a rack type coproduct which is quasi-coassociative, together with the corresponding associator. The coproduct introduced below is the non-parametric version of the one constructed in \cite{Doikoup}, Proposition 3.9.
\begin{thm}\label{binaryhom} Let $(X, \triangleright)$ be a rack, ${\cal A}$ be the rack algebra and $\Delta: {\cal A} \to {\cal A}\otimes {\cal A},$ such that 
$
 ~\Delta(q_a^{\pm1})=q_a^{\pm1}\otimes q_a^{\pm1},$ $
 ~\Delta(h_b)=\underset{\underset{b_1 \triangleright b_2 = b}{b_1,b_2\in X,}}{\sum}h_{b_1}\otimes h_{b_2}.$
Let also $\Phi \in {\cal A}^{\otimes 3}$ be the invertible element defined by, $ \Phi:=\underset{a\in X}{\sum}h_a\otimes1\otimes q_a.$
Then $({\cal A}, \Delta, \Phi)$ is a non-counital quasi-bialgebra.
\end{thm}
\begin{proof} To prove that $({\cal A}, \Delta,\Phi)$ is a non-counital quasi-bialgebra we need to show that conditions of Definition \ref{qbi} hold.
\begin{enumerate}
\item  We first show that $\Delta$ is a unital algebra homomorphism. For the invertible elements $q_a$ the algebraic relations are obviously preserved component-wise.
Moreover,
\begin{equation}
 \Delta(h_a)\Delta(h_b)=\delta_{a,b}\Delta(h_a),\qquad
 \sum_{a\in X}\Delta(h_a)=\sum_{a, b \in X}h_a\otimes h_b=1\otimes1. \nonumber
\end{equation}
For the mixed relations, we recall that
$h_a q_b =q_b h_{b \triangleright a}$, thus due to the self-distributivity condition for all $a_1, a_2, b \in X,$ $b \triangleright (a_1 \triangleright a_2) = ( b\triangleright a_1)\triangleright(b \triangleright a_2 )$:
\begin{eqnarray}
 \Delta(h_a)(q_b\otimes q_b)=(q_b \otimes q_b)( \sum_{\underset{b\triangleright(a_1 \triangleright a_2) = b\triangleright a}{a_1,a_2\in X}}  h_{b \triangleright a_1} \otimes h_{b \triangleright a_2}) = (q_b \otimes q_b)\Delta(h_{b\triangleright a}).
   \nonumber
\end{eqnarray}

\item  We next show quasi-coassociativity. For $q_a \in {\cal A},$ $\Delta(q_a)=q_a^{\otimes2}$, which trivially satisfies condition (1) of Definition \ref{qbi} via the rack algebra relations. For $h_s$, $s\in X$ we obtain:\\
$
 (\Delta\otimes\id)\Delta(h_s)
  =\underset{(a\triangleright b)\triangleright d=s}{\sum}
       h_a\otimes h_b\otimes h_d,\quad
 (\id\otimes\Delta)\Delta(h_s)
  =\underset{a\triangleright(b\triangleright d)=s}{\sum}
       h_a\otimes h_b\otimes h_d.$

We then explicitly evaluate:
\begin{equation}
\Phi\,(\Delta\otimes\id)\Delta(h_s) = \sum_{(a\triangleright b)\triangleright d=s}
 h_a\otimes h_b\otimes q_a h_d, ~~~ (\id\otimes\Delta)\Delta(h_s)\,\Phi= \sum_{a\triangleright(b\triangleright e)=s}
 h_a\otimes h_b\otimes h_eq_a. \nonumber
\end{equation}
Set $d=a\triangleright e$  in the first of the two expressions above and use
$q_a h_{a\triangleright e}=h_e q_a$.  Self-distributivity
leads to
$(a\triangleright b)\triangleright(a\triangleright e)=s=a\triangleright(b\triangleright e)$.  This proves quasi-coassociativity on $h_s$ and hence
on all of ${\cal A}.$

\item Finally, we show the pentagon identity. We obtain,\\
$
 (1\otimes\Phi)(\id\otimes\Delta\otimes\id)(\Phi)(\Phi\otimes1)
   =\underset{a,b\in X}{\sum}h_a\otimes h_b\otimes q_a\otimes q_bq_a. \nonumber
$
\\
$
 (\id\otimes\id\otimes\Delta)(\Phi)
 (\Delta\otimes\id\otimes\id)(\Phi)
 =\underset{a,b\in X}{\sum}h_a\otimes h_b\otimes q_a\otimes q_aq_{a\triangleright b}.
$
\\
These expressions are equal by the defining relation
$q_bq_a=q_aq_{a\triangleright b}$.
\qedhere
\end{enumerate}
\end{proof}
In general, the coproduct $\Delta(h_a)$ on the orthogonal idempotents 
admits no counit compatible with the defining relations.  Thus, the structure $(\mathcal A,\Delta,\Phi)$ of Theorem \ref{binaryhom} is naturally a non-counital quasi-bialgebra.  

Notice also that although the coproducts introduced in Theorem \ref{binaryhom} provide a rack algebra homomorphism they do not intertwine in general with the rack algebra universal $R$-matrix. In fact, ${\cal R}\Delta(q_a) = \Delta(q_a) {\cal R},$ but $\Delta^{(op)}(h_a) {\cal R}\neq {\cal R}\Delta(h_a).$
There is however another algebra homomorphism described in the following lemma, which also provides general intertwining relations with rack $R$-matrix.  Note that in the following we consider in general the central element $\underset{a\in X}{\sum}h_a = c,$ (see Lemma \ref{lemmac}) not to be necessarily the unit element or invertible.

\begin{lemma}\label{binary2} 
Let $(X, \triangleright)$ be a quandle, ${\cal A}$ be the quandle algebra and let $\underset{a\in X}{\sum}h_a = c$ be the central element of Lemma \ref{lemmac}, $c\neq 1$ in general and not necessarily invertible. Also let
$\Delta_d: {\cal A} \to {\cal A}\otimes {\cal A},$ such that, for all $a \in X$
$\Delta_d(q_a^{\pm1})=q_a^{\pm1}\otimes q_a^{\pm1}$ and
$\Delta_d(h_a)=h_a \otimes h_a.$ Then,
\begin{enumerate}
\item $\Delta_d: {\cal A}\to {\cal A}\otimes {\cal A}$ is a unital algebra homomorphism and is coassociative.
\item $\Delta_d^{(op)}(x) {\cal R} = {\cal R} \Delta_d(x),$ $x \in {\cal A},$ where $\Delta_d^{(op)} = \tau \circ \Delta_d,$ and $\tau: {\cal A} \otimes {\cal A} \to {\cal A} \otimes {\cal A},$ such that $a\otimes b \mapsto b\otimes a.$
\end{enumerate}
\end{lemma}
\begin{proof}
It is directly confirmed that $\Delta_d(q_a),$ $\Delta_d(h_b)$ satisfy all the algebraic relations of the rack algebra. Also the coproduct is obviously coassociative, in particular, $\Delta_d^{(3)}(h_a) =h_a \otimes h_a \otimes h_a.$

\item The statement is immediately verified by direct computation and by employing the algebraic relations. In particular,  $\Delta_d(h_a){\cal R} = {\cal R} \Delta_d(h_a)$, $a \in X$ holds due to the quandle property $a\triangleright a =a,$  $a\in X.$
\end{proof}
Henceforth, we return to the standard normalization$\underset{a\in X}{\sum}h_a=1_{\mathcal A}$.

\subsection{A ternary algebra homomorphism for the core quandle}
\noindent Henceforth, we focus on the core quandle and the associated $R$-matrix. Specifically, we introduce a ternary coproduct-type map that is an algebra homomorphism for the specific quandle (see also \cite{tern1, tern3} on ternary Hopf algebras as well as on quantum and Hopf heaps \cite{Brez, Sko}). Given the ternary coproduct we are also able to derive suitable intertwining relations with the universal $R$-matrix.
\begin{rem} \label{remt}
Let $(X, +)$ be an abelian group and define for all $a,b \in X,$
$a\triangleright b=2a-b,$ ($-b$ is the inverse of $b$ in the group) i.e. $(X, \triangleright)$ is the abelian core quandle. We call the associated quandle algebra the core quandle algebra (see also Definition \ref{qualgd}).
\end{rem}
Before we state our main theorem we recall the notion of a {\it heap}, introduced in \cite{Pru, Baer}, which is an algebraic structure equipped with a ternary operation that satisfies associativity and the Mal'cev identities  \cite{Pru, Baer, Susk}.

\begin{defn}
A heap is a nonempty set $H$ equipped with a ternary operation:
$[-,-,-]:H\times H\times H\to H,$
such that for all $a,b,c,d,e \in H$:
\begin{enumerate}
\item 
$[[a,b,c],d,e]=[a,b,[c,d,e]]$ (Associativity).

\item $[a,b,b]=a=[b,b,a]$ (Mal'cev identities).
\end{enumerate}
\end{defn}
We say that $H$ is an abelian heap, if for all $a,b,c \in H,$ $[a,b,c]=[c,b,a].$
\begin{rem} \label{remh}
If $(G,\cdot)$ is a group, define
$[a,b,c]=a\cdot b^{-1}\cdot c.$
This operation makes $G$ a heap.  
A typical example of an abelian heap is the set of integers $\mathbb{Z}_n:= \big \{0,1,2, \ldots, n-1\big \}$, with the ternary operation
$[a,b,c]=a-b+c ~(\mbox{mod} ~n),$ for all $a,b,c \in \mathbb{Z}_n.$ 
\end{rem}

We also give the definition of a non-counital ternary bialgebra.
\begin{defn} \label{deftern}
We call a pair $({\cal A},\mathscr{T})$ a non-counital ternary bialgebra if ${\cal A}$ is an associative unital algebra and $ \mathscr{T}: {\cal A}\to {\cal A}^{\otimes3}$ is an algebra homomorphism satisfying ternary coassociativity, i.e.
$$ ~(\mathscr{T} \otimes\id\otimes \id)\mathscr{T}
 = (\id\otimes \mathscr{T} \otimes\id)\mathscr{T}
 = (\id \otimes\id \otimes \mathscr{T})\mathscr{T}.$$
\end{defn}
\begin{thm}\label{gamma}
Let $(X,+)$ be an abelian group and define for all $a,b \in X,$
$a\triangleright b=2a-b, $ i.e. $(X, \triangleright)$ is the abelian core quandle. 
Consider also the ternary heap law for all $a,b,c \in X,$ $ ~[a,b,c]=a-b+c$ (Remark \ref{remh}).

Define a ternary map on the (abelian) core
quandle algebra (see also Remark \ref{remt} and Definition \ref{qualgd}), $\mathscr{T}: {\cal A} \to {\cal A}^{\otimes 3}$ such that
$~\mathscr{T}(q_a^{\pm1})=q_a^{\pm1}\otimes q_a^{\pm 1} \otimes q_a^{\pm 1}$ and 
$~\mathscr{T}(h_s)=\underset{\underset{[a,b,c]=s}{a,b,c \in X}}{\sum}h_a\otimes h_b\otimes h_c.$ 
\begin{enumerate}
    \item Then,  $({\cal A}, \mathscr{T})$ is a non-counital ternary bialgebra.
\item Let also ${\cal R} = \underset{a \in X}{\sum} h_a \otimes q_a$ be the associated universal $R$-matrix. Define also $\mathscr{T}_{21} := \tau_{12} \circ \mathscr{T}$ and $\mathscr{T}_{32} := \tau_{23} \circ \mathscr{T},$ where $\tau: {\cal A} \otimes {\cal A} \to {\cal A} \otimes {\cal A},$ such that $a\otimes b \mapsto b \otimes a.$ 
\begin{enumerate}
    \item Then, for $x\in {\cal A}$
$~\mathscr{T}_{21}(x) {\cal R}_{12} = {\cal R_{12}} \mathscr{T}(x)$ and $~\mathscr{T}_{32}(x) {\cal R}_{23} = {\cal R_{23}} \mathscr{T}(x),$ where ${\cal R}_{12} = {\cal R} \otimes 1_{\mathcal A}$ and ${\cal R}_{23} = 1_{\mathcal A} \otimes {\cal R}.$ 

\item If in addition $q_aq_bq_c = q_{[a,b,c]},$ for all $a,b,c \in X,$ then
$(\id \otimes \mathscr{T}) {\cal R} = {\cal R}_{14}{\cal R}_{13} {\cal R}_{12}$ and $(\mathscr{T} \otimes \id){\cal R} ={\cal R}_{14}{\cal R}_{24}{\cal R}_{34}.$
\end{enumerate}
\end{enumerate}
\end{thm}
\begin{proof} The proof is based primarily on the quandle algebra relations and the choice of the core quandle.

\begin{enumerate}
\item  We show that $\mathscr{T}$ is a unital algebra homomorphism and satisfies ternary coassociativity. 

The relations among the elements $q_a^{\pm 1}$ are clearly preserved. Moreover, due to the orthogonal-idempotent conditions for $h_a$ ($c=1$):
$~\mathscr{T}(h_s) \mathscr{T}(h_t)=\delta_{s,t} \mathscr{T}(h_s)$ and 
 $\underset{s\in X}{\sum}\mathscr{T}(h_s)=1^{\otimes3}.$

For the core quandle the defining mixed relations become
$q_ah_{2a-b} =h_bq_a.$  
We also observe $[2a-b, 2a-c,2a-d] = a \triangleright [b,c,d],$ then,
$~\mathscr{T}(h_s) \mathscr{T}(q_a) = \mathscr{T}(q_a) \mathscr{T}(h_{2a-s}).$
And this proves that
$\mathscr{T}$ is an algebra homomorphism.

Moreover, for the abelian heap full associativity holds,\\
$
 [[a,b,c],d,e]=[a,[b,c,d],e]=[a,b,[c,d,e]]
   =a-b+c-d+e.$
For the elements $q_a^{\pm 1},$ $a \in X,$ $ ~(\mathscr{T} \otimes\id\otimes \id)\mathscr{T}(q_a)
 = (\id\otimes \mathscr{T} \otimes\id)\mathscr{T}(q_a)
 = (\id \otimes\id \otimes \mathscr{T})\mathscr{T}(q_a) = q_a^{\otimes 5}.$
For the elements $h_a,$ $a\in X,$ by the associativity of the abelian heap operation, we obtain
\begin{eqnarray} 
(\mathscr{T} \otimes\id\otimes \id)\mathscr{T}(h_a)
 &=& (\id\otimes \mathscr{T} \otimes\id)\mathscr{T}(h_a)
 = (\id \otimes\id \otimes \mathscr{T})\mathscr{T}(h_a) \nonumber\\ &=&
 \sum_{{\underset{1\leq i\leq 5}{\sum}}(-1)^{i+1}a_i=a}
 h_{a_1}\otimes h_{a_2} \otimes \cdots\otimes h_{a_5}. \nonumber
\end{eqnarray}
We conclude that $({\cal A}, \mathscr{T})$ is a non-counital ternary bialgebra.
\item Consider now the associated universal $R$-matrix ${\cal R}=  \underset{a \in X}{\sum} h_a \otimes q_a :$
\begin{enumerate}
\item For the invertible elements $q_a,$ $a\in X,$
${\cal R}( q_a\otimes q_a)=(q_a \otimes q_a){\cal R}.$ 
For $h_a$, $a\in X,$ recall ${\cal R}_{12}=\underset{b\in X}{\sum} h_b\otimes q_b\otimes1$ and
$h_aq_b=q_b h_{b\triangleright a}$. Then, using $a_1 -a_2 +a_3 = a_2 - a_2\triangleright a_1 +a_3$
\begin{eqnarray}
\qquad \qquad \mathscr{T}_{21}(h_a) {\cal R}_{12} 
 =\sum_{[a_1,a_2,a_3]=a} h_{a_2}\otimes h_{a_1}q_{a_2}\otimes h_{a_3}
 =\sum_{[a_1,a_2,a_3]=a}h_{a_2}\otimes q_{a_2} h_{a_2 \triangleright a_1}\otimes h_{a_3}
   ={\cal R}_{12} \mathscr{T}(h_a). \nonumber
\end{eqnarray}
Similarly, $\mathscr{T}_{32}(h_a) {\cal R}_{23} = {\cal R}_{23} \mathscr{T}(h_a).$

\item We first immediately observe that ${\cal R}_{14} {\cal R}_{13} {\cal R}_{12} = \underset{a\in X}{\sum} h_a \otimes \mathscr{T}(q_a) = (\id \otimes \mathscr{T}){\cal R}.$ Similarly,
\begin{eqnarray}
{\cal R}_{14} {\cal R}_{24} {\cal R}_{34} =  \sum_{a, b,c \in X} h_a \otimes h_b \otimes h_c \otimes q_{[a,b,c]}
= \sum_{s \in X} \mathscr{T}(h_s) \otimes q_s = (\mathscr{T} \otimes \id) {\cal R},
\end{eqnarray}
where $\mathscr{T}(h_s)= \underset{[a,b,c] =s}{\sum} h_a \otimes h_b \otimes h_c. $
\qedhere
\end{enumerate}
\end{enumerate}
\end{proof}

\begin{rem} \label{counit}
Let $e$ be the neutral element of the abelian group $(X,+)$ in Theorem \ref{gamma}. Consider a linear 
map $\epsilon: {\cal A}\to \mathbb{C}$ defined by: $~\epsilon(h_a)=\delta_{a,e},$ $~\epsilon(q_a^{\pm1})=1.$ 
Then, 
\begin{enumerate}
\item $(\epsilon\otimes\epsilon\otimes\id)\mathscr{T}(h_a) = (\id\otimes\epsilon\otimes\epsilon)\mathscr{T}(h_a)=h_a$
\item $(\epsilon\otimes\epsilon\otimes\id)\mathscr{T}(q_a^{\pm1})  = (\epsilon\otimes\id \otimes \epsilon)\mathscr{T}(q_a^{\pm1}) =(\id\otimes\epsilon\otimes\epsilon)\mathscr{T}(q_a^{\pm1})= q_a^{\pm 1},$
\end{enumerate}
and $(\epsilon\otimes\id\otimes\epsilon)\mathscr{T}(h_a) = h_{-a}.$ Notice that $\epsilon$ is not, in general, an algebra homomorphism. Thus, $\epsilon$ should not be regarded as a counit of the ternary bialgebra in the usual bialgebraic sense.

If we assume for the abelian core quandle $(X, \triangleright)$ that, $q_a q_b q_c = q_{[a,b,c]},$ where $[a,b,c]: X^{\times 3} \to X,$ such that $[a,b,c] =a-b+c,$ then it follows that $q_a^{2} =1_{\cal A}.$


 \end{rem}
\begin{cor} Let \((X,+)\) be a finite abelian group and \((X,\triangleright)\) be a rack. Let also \(\mathcal R\) be the associated universal rack \(\mathcal R\)-matrix and define \(\mathcal T(h_s)\) as in Theorem \ref{gamma}. Then the intertwining relation
\[
\mathcal T_{21}(h_s)\mathcal R_{12}
=\mathcal R_{12}\mathcal T(h_s),\qquad s\in X,
\]
holds if and only if \((X,\triangleright)\) is the abelian core quandle associated with \((X,+)\).
\end{cor}
\begin{proof} If $(X, \triangleright)$ is the abelian core quandle, the intertwining relation follows from Theorem \ref{gamma}. Conversely, comparing corresponding coefficients as in the proof of Theorem \ref{gamma}, we obtain
$~
a-b+c=b-(b\triangleright a)+c,$
hence $b\triangleright a=2b-a$, for all $a,b\in X.$
\end{proof}

\begin{rem} \label{aa}
Recall the fundamental representation for any rack algebra $\rho: {\cal A} \to \EEnd(\mathbb{C}^n),$ 
such that $h_a \mapsto e_{aa},$ $q_a \mapsto \underset{x\in X}{\sum}e_{x, a\triangleright x}$ 
and ${\cal R} \mapsto R =\underset{a,b\in X}{\sum} e_{aa} \otimes e_{b, a\triangleright b}.$
Recall also the braid solution $r= {\cal P}R,$ where ${\cal P}$ is the permutation operator. 

For the abelian core quandle braid solution in particular,
it follows from Theorem \ref{gamma} that\\ $ \big[\rho^{\otimes 3} (\mathscr{T}(x)),\ r_{12}\big ] =\big[\rho^{\otimes 3} (\mathscr{T}(x)),\ r_{23}\big ]  =0,$ $x \in {\cal A},$ where in general $\big [\ ,\ \big ]: {\End(\mathbb{C}^n)}^{\otimes N} \times {\End(\mathbb{C}^n)}^{\otimes N} \to {\End(\mathbb{C}^n)}^{\otimes N},$ such that $\big[a,\ b \big ] = ab - ba.$
 
The ternary coassociativity yields a well-defined $N$-coproduct 
$\mathscr{T}^{(N)}: {\cal A} \to {\cal A}^{\otimes N}$ for all odd $N=2m+1$ ($\mathscr{T}:= \mathscr{T}^{(3)},$ $\mathscr{T}^{(1)} = \id$). In general,
$$\mathscr{T}^{(2m+1)}: = (\id \otimes \id \otimes \mathscr{T}^{(2m-1)})\mathscr{T} = (\mathscr{T}^{(2m-1)} \otimes \id \otimes \id)\mathscr{T} =  (\id  \otimes \mathscr{T}^{(2m-1)} \otimes \id )\mathscr{T},  $$
hence, $~
 \mathscr{T}^{(N)}(q_a)=q_a^{\otimes N},~~
\mathscr{T}^{(N)}(h_a)=
 \underset{{\underset{1\leq i\leq N}{\sum}}(-1)^{i+1}a_i=a}{\sum}
 h_{a_1}\otimes\cdots\otimes h_{a_N}. $

And by Theorem \ref{gamma}, we conclude,
$~\big [ r_{j,j+1},\ \rho^{\otimes N}(\mathscr{T}^{(N)}(x)) \big] =0,$ for $1\le j<N,$ $x\in {\cal A},$ where $r_{j,j+1} := \id^{\otimes(j-1)} \otimes r \otimes \id^{\otimes (N -j-1)}.$ 
\end{rem}

\subsection{FRT construction of generalized rack algebras}
This subsection serves as a warm-up for the spectral FRT
formulation for the cubic dihedral quandle, developed in
the subsequent section. We first recall the construction
of generalized rack algebras within the FRT framework.
The FRT construction associated with rack-type braids
was studied in \cite{Farin} in connection with Nichols
algebras \cite{Andru}. Our point of view here is to highlight the FRT formulation
as the central framework for the investigation of the
algebraic and coalgebraic structures associated with
rack-type braids and their spectral generalizations, the latter being studied in the subsequent section.

\begin{defn} \label{frt0}
Let $r \in \EEnd({\mathbb C}^n\otimes {\mathbb C}^n)$ be a solution of the braid equation. Let $X$ be a finite set of cardinality $n,$ and 
$t  := \underset{a,b\in X}{\sum} e_{a,b} \otimes t_{a,b} \in  \EEnd(\mathbb{C}^n) \otimes {\mathfrak A}$. The quantum algebra  ${\mathfrak A}$ associated with the solution $r$ is defined as the quotient of the free unital, associative ${\mathbb C}$-algebra, generated by indeterminates $\Big \{ t_{a,b}|\ a,b \in X\Big\}$ and relations 
\begin{equation}
r_{12}\ t_1\ t_2 = t_1\ 
t_2\  r_{12}, \label{RTT0}
\end{equation}
$r_{12} =r \otimes  1_{\mathfrak A },$  
$t_{1}=\underset{{a,b \in X }}{\sum}e_{a,b}\otimes 1_n \otimes  t_{a,b}$\footnote{Notice that in $t$ in addition to the indices 1 and 2 in (\ref{RTT0}), usually called ``auxiliary'', there is also an implicit ``quantum index'' $3$ associated to ${\mathfrak A},$ 
which for now is omitted, i.e. one writes $t_{13},\ t_{23}$.}, $t_{2}=\underset{a,b \in X}{\sum} 1_n \otimes  e_{a,b}\otimes  t_{a,b}$ ($1_n$ is the $n \times n$ identity matrix). 
\end{defn}
We may now derive the RTT presentation of the quantum algebra associated with a rack-type braid.
\begin{pro} \label{qgroup}
Let $(X, \triangleright)$ be a finite rack of cardinality $n$ and $r = \underset{a,b \in X}{\sum} e_{a,b} \otimes e_{b, b\triangleright a}$ be a rack-type braid. Let also $t := \underset{a,b\in X}{\sum} e_{a,b} \otimes t_{a,b} \in  \EEnd(\mathbb{C}^n) \otimes {\mathfrak A},$  be invertible and satisfy (\ref{RTT0}). Then, the associated quantum algebra (general rack quantum algebra) $\mathfrak{A}$
is generated by indeterminates $t_{a,b},$ $a,b \in X,$ subject to relations:
\begin{eqnarray}
t_{a,d} t_{b,c} = t_{b,c}  t_{b \triangleright a, c \triangleright d}, \quad a,b,c,d\in X. \label{qualg0}
\end{eqnarray}
\end{pro}
\begin{proof} The proof is direct; by substituting the explicit expressions of the braid solution $r$ and $t$ in (\ref{RTT0}) and comparing the left and right hand sides we arrive at (\ref{qualg0}).
\end{proof}

\begin{pro} \label{AA}
Let $\mathfrak{A}$ be the unital ${\mathbb C}$-algebra generated by $ \big \{t_{a,b}\mid a,b\in X\big \}$ 
and relations given by Proposition \ref{qgroup}. Assume also that $t^T$ is invertible, where $t^T$ denotes transposition on the auxiliary space i.e. $t^T = \underset{a,b \in X}{\sum} e_{a,b}\otimes t_{b,a}.$ Then, the quadruple $(\mathfrak{A}, \Delta, \epsilon, s)$ is a Hopf algebra with
\begin{enumerate}
\item a coproduct: $\Delta: \mathfrak{A} \to \mathfrak{A}  \otimes  \mathfrak{A},$ 
such that 
$ \Delta(t_{a,b})= \underset{c\in X}{\sum}  t_{c,b}\otimes t_{a,c},$ 
for all $a,b \in X.$ 

\item counit: $\epsilon: \mathfrak{A} \to {\mathbb C},$ such that $\epsilon(t_{a,b}) = \delta_{a,b}$ for all $a,b \in X.$

\item antipode: $s: \mathfrak{A} \to\mathfrak{A}, $ such that $\underset{c\in X}{\sum} s(t_{c,b}) t_{a,c} =\underset{c\in X}{\sum} t_{c,b} s(t_{a,c}) =\delta_{a,b} 1_{\mathfrak A}. $
\end{enumerate}
\end{pro}
\begin{proof} We obtain the coproduct of the elements $t_{a,b},$ $a,b \in X$ and also use the axioms of the Hopf algebra.
\begin{enumerate}
\item The RTT quantum algebra ${\mathfrak A}$ is equipped with a coproduct $\Delta: {\mathfrak A} \to {\mathfrak A}^{ \otimes 2} $ \cite{FRT, Drinfeld}, defined as follows.
For the invertible matrix element $t = \underset{a, b \in X }{\sum} e_{a,b} \otimes t_{a,b} \in \EEnd(\mathbb{C}^n) \otimes {\mathfrak A},$ define
\begin{equation}
{\mathrm T}_{1;34}: = (\id \otimes \Delta) t = t_{14} t_{13}.\nonumber
\end{equation}
${\mathrm T}$ satisfies relation (\ref{RTT0}) (i.e. $\Delta: {\mathfrak A} \to \mathfrak{A}^{ \otimes 2}$ is an algebra homomorphism) and is expressed as $(\id \otimes \Delta) t = \underset{x,y \in X}{\sum} e_{x,y} \otimes \Delta(t_{x,y});$ specifically, $\Delta(t_{x,y}) = \underset{z \in X}{\sum} t_{z,y} \otimes t_{x,z}.$
\\ The coproduct is coassociative, and the higher
coproducts are consistently defined as $(\Delta^{(N-1)} \otimes \id)\Delta=(\id \otimes \Delta^{(N-1)}  )\Delta= \Delta^{(N)},$ $\Delta^{(2)} =: \Delta.$

Given the coproduct for the elements $t_{a,b} \in \mathfrak{A},$ then from the axioms of a Hopf algebra we may uniquely identify, whenever they exist,  the counit $\epsilon: {\mathfrak A} \to {\mathbb C}$ and the antipode  $s:{\mathfrak A} \to {\mathfrak A}$ of the elements $t_{a,b}$. Indeed, 

    \item The counit axioms, $(\epsilon \otimes \id ) \Delta(t_{a,b}) =  (\id \otimes \epsilon)\Delta(t_{a,b}) = t_{a,b}$ give $\epsilon(t_{a,b}) = \delta_{a,b}.$ Consequently, $(\id\otimes \epsilon) t = 1_n,$ where $1_n$ is the $n$-dimensional identity matrix. The counit is an RTT algebra homomorphism.

    \item  The antipode axioms, $m(s \otimes \id)\Delta(t_{a,b}) = m (\id \otimes s)\Delta(t_{a,b}) = \epsilon(t_{a,b})1_{\mathfrak{A}},$ where $m: \mathfrak{A} \otimes \mathfrak{A} \to \mathfrak{A},$ $m(a\otimes b)= ab,$ lead to the relations
\begin{equation}
\sum_{c\in X}s(t_{c,b})t_{a,c}
=\sum_{c\in X}t_{c,b}s(t_{a,c})
=\delta_{a,b}1_{\mathfrak A}. \nonumber
\end{equation}
Assuming that $t^{T}$ is invertible, the preceding relations are expressed
compactly as
$~
(\id\otimes s)t^{T}
=(t^{T})^{-1}.$
This prescription determines the antipode on the
generators and extends consistently as
an algebra antihomomorphism of $\mathfrak A$. 
Recall also that $r^{T_{12}} = r^{-1},$ where $r$ is the rack braid and $^{T_{12}}$ denotes transposition in both spaces in the tensor product.
 \qedhere
\end{enumerate}
\end{proof}

We have assumed in Proposition \ref{AA} that $t$ and $t^{T}$ are invertible. Formally the matrix invertibility
is described by expressing $t = D + O,$ where $D = \underset{a\in X}{\sum} e_{a,a} \otimes t_{a,a}$ is invertible and $O =\underset{a\neq b\in X}{\sum} e_{a,b} \otimes t_{a,b},$ then formally, $t^{-1} = \underset{k\geq 0}{\sum} (-D^{-1}  O)^k D^{-1}.$ If $O$
is strictly upper or lower triangular, the series
terminates at $k=n-1$. In general, a nilpotency condition $(D^{-1}O)^m =0$ terminates the formal series.
For the formal decomposition $t=D+O$
introduced above, we obtain
$
~(t^{T})^{-1}
=\sum_{k\geq0}
(-D^{-1}O^{T})^kD^{-1}.$

A special case of the generalized rack
quantum algebra is obtained by considering the
diagonal generating matrix
$
~t=\underset{a\in X}{\sum}e_{a,a}\otimes q_a,
$
where the elements $q_a$ are invertible. In this
case, the RTT relations (\ref{qualg0}) reduce to
the familiar rack algebra relations $~
q_aq_b=q_bq_{b\triangleright a},
~ a,b\in X,
$
whereas the coproduct, counit and antipode reduce to:
$
\Delta(q_a)=q_a\otimes q_a,~
\epsilon(q_a)=1,~
s(q_a)=q_a^{-1}.
$
Thus, the algebra generated by the invertible elements
$q_a$ of the underlying rack algebra is recovered
as a special case of the general FRT construction.

\begin{rem} \label{anti}
Let $(X, \triangleright)$ be a finite rack of cardinality $n.$  Set $\kappa(a): =a\triangleright a,$
$K=\underset{a\in X}{\sum}e_{\kappa(a),a}$
and $u=t^{-1}$, then the RTT relations imply for $a,b,x,y\in X,~$
$
u_{a,L_x^{-1}(b)}t_{x,y}
=t_{x,y}u_{L_y(a),b},
$
where $L_x(a): =x\triangleright a$. Hence,
$~
\underset{z\in X}{\sum}t_{z,x}u_{y,\kappa(z)}
=\underset{z\in X}{\sum}u_{L_x^{-1}(y),z}t_{z,x}
=\delta_{y,\kappa(x)}.
$
Equivalently, in matrix form, $t^TK^{-1}u^T=K^{-1}$ ($K^T = K^{-1}$), which yields
$
(t^T)^{-1}=K^{-1}(t^{-1})^TK.$
Recalling the antipode prescription of Proposition \ref{AA},
we obtain
$~
(\id\otimes s)t=K^{-1}(t^{-1})K,~(\id\otimes s^2)t=K^{-1}tK,
$ where we have used $(\id \otimes s)t^{-1} = t,$ which follows directly from the antipode axioms and the coproduct
$
(\mathrm{id}\otimes\Delta)t^{-1}=t_{13}^{-1}t_{14}^{-1}.
$
Thus, the antipode is involutive whenever $[K,t]=0$.
In particular, for a quandle $\kappa=\id$ and $K=1$,
hence $s^2=\id$. In this case, $s$ is also the antipode
associated with the opposite coproduct
$(\id\otimes\Delta^{(\mathrm{op})})t=t_{13}t_{14}$.
\end{rem}

\section{The dihedral quantum current algebra}
\noindent
We focus in this section on the cubic dihedral quandle $(X, \triangleright),$ where $X = {\mathbb Z}_3$  and $a\triangleright b = 2a -b~\pmod 3,$ $a,b \in \mathbb {Z}_3$ (see also Example \ref{exx}) and study the associated quantum current algebra and bialgebra structures.
We consider the cubic dihedral quandle braid solution, $r\in \EEnd{(\mathbb{C}^3\otimes \mathbb{C}^ {3})},$ such that ${r} = \underset{a,b \in {\mathbb Z}_3}{\sum} e_{a,b} \otimes e_{b, b\triangleright a}$ and $r^3 =1^{\otimes 2},$ (see also \cite{Doikoubraid}). Before we proceed with our analysis we recall some standard notation that will be used below: the set of non-zero complex numbers is denoted ${\mathbb C}^*$ and the set of positive integers is denoted ${\mathbb N}^*.$

An explicit table of the action $\triangleright$ is presented below for the cubic dihedral quandle (see also \cite{Doikoutw})
and $X = \{x_1=0, x_2=1, x_3=2 \}:$
\begin{center}
\begin{tabular}{ |c|c|c|c| }
\hline
$\triangleright$ & $x_1$ & $x_2$ & $x_3$\\
\hline
\multirow{3}{2em}{\ $x_1$ \\ \ $x_2$\\ \ $x_3$ }
& $x_1$ & $x_3$ & $x_2$ \\
& $x_3$ & $x_2$ & $x_1$ \\
& $x_2$ & $x_1$ & $x_3$ \\
\hline
\end{tabular}
\end{center}
Then, using the table above we can write $r = \underset{x,y \in X}{\sum}e_{x, y} \otimes e_{y, y\triangleright x }$ explicitly as a $9\times 9$ matrix:
\begin{equation}
r=
\begin{pmatrix} 1 & 0 & 0 & 0& 0& 0& 0& 0&0 \\
0& 0& 0& 0 &0 & 1& 0&0 &0 \\
 0& 0& 0& 0& 0& 0& 0 &1 &0 \\
0& 0& 1& 0 &0 & 0& 0&0&0 \\
0& 0& 0& 0 &1 & 0& 0&0&0 \\ 
0& 0& 0& 0 &0 & 0& 1&0 &0\\ 
0& 1& 0& 0 &0 & 0& 0&0 &0\\
0& 0& 0& 1 &0 & 0& 0&0 &0\\
 0& 0& 0& 0 &0 & 0& 0&0&1\\
 \end{pmatrix}. \label{rr}
\end{equation}
We now consider the Baxterization of the cubic dihedral quandle braid solution. The Baxterization of the same braid in the context of an integrable anyon model is achieved in \cite{links}, whereas spectral $R$-matrices and quantum integrable spin chains associated with higher dihedral quantum doubles have also been studied in \cite{Finch1, Finch2}.
\begin{lemma} \label{baxt} 
Let $r =\underset{a,b \in X}{\sum} e_{a,b} \otimes e_{b, b\triangleright a}  \in \EEnd{(\mathbb{C}^3 \otimes \mathbb{C}^{3})}$ be the cubic dihedral quandle braid solution ($X = {\mathbb Z}_3$ and $a\triangleright b = 2a -b~\pmod 3,$ $a,b \in \mathbb {Z}_3$ ). 
Then, for $z \in \mathbb{C}^*,$ the Baxterized braid 
$
\check R(z)
=
{\bf 1}+(z^{-1}-1)r^{-1}+(z-1)r$ (${\bf 1} := 1^{\otimes 2}$)  satisfies the multiplicative spectral braid equation, $z,w\in {\mathbb C}^*$:
$
~\check R_{12}(w)\ \check R_{23}(z)\ \check R_{12}(zw^{-1})
=
\check R_{23}(zw^{-1})\ \check R_{12}(z)\ \check R_{23}(w).
$
\end{lemma} 
\begin{proof}
The statement is verified by direct computation using the properties of $r$ and the cubic dihedral quandle.
\end{proof}
Moreover, $R(z) = {\cal P} \check R(z)$ (recall $\cal P$ is the permutation operator) satisfies the spectral Yang-Baxter equation:
\begin{equation}
R_{12}(zw^{-1})\ R_{13}(z)\ R_{23}(w) = R_{23}(w)\ R_{13}(z)\ R_{12}(zw^{-1}). \label{YBE22}
\end{equation}

Given that any solution of the braid (and Yang-Baxter) equation is defined up to an overall spectral-parameter-dependent  multiplicative factor, it is convenient to express the Baxterized cubic dihedral braid solution as 
\begin{equation}
\check R(z)
= z^{-2}r^{-1}+z^{-1} \mathcal{J}+r,
~~\mbox{where} ~~ \mathcal{J}: = {\bf 1}-r-r^{-1} \label{remrr}
\end{equation}
and $R(z) = {\cal P}\check R(z)$ satisfies the Yang-Baxter equation. Notice also that
\begin{equation}
    \check R(z) \check R(z^{-1}) = f(z) {\bf 1}, \quad R(z) R_{21}(z^{-1}) = f(z) {\bf 1}, \label{cross}
\end{equation}
where $f(z) = 1 + (z-1)^2 + (z^{-1}-1)^2.$

\subsection{Spectral FRT construction for the cubic dihedral quandle current algebra}
We now employ the FRT \cite{FRT} construction associated with the Baxterized $R$-matrix of Lemma \ref{baxt}, (\ref{remrr}) to derive the associated quantum current algebra, referred to as the general {\it cubic dihedral quantum current algebra} (we sometimes omit the adjective ``cubic'' in this manuscript to simplify the notation). We first consider the most general scenario and identify the defining relations of the general current algebra together with its Hopf algebra structure. We then focus on special diagonal-type zero modes, derive the defining relations of the positive and negative current sectors, as well as their mixed relations, and recover the underlying dihedral quandle algebra by imposing extra suitable relations on the zero modes. We further establish a Hopf algebra structure on the negative current subalgebra and extend the heap-induced ternary coproduct to the full current algebra.

We recall the definition of quadratic algebras $\mathfrak{A}$ associated with any solution of the Yang–Baxter equation, which emerge from the spectral FRT construction \cite{FRT}. 
\begin{defn} \label{frt1}
Let $R(z_1,z_2)\in \EEnd({\mathbb C}^n\otimes {\mathbb C}^n)$ be a solution of the Yang-Baxter equation (\ref{YBE22}), $z_1,z_2 \in {\mathbb C}^*.$ Let also $X$ be a finite set of cardinality $n,$ and $L(z)  := \underset{a,b\in X}{\sum} e_{a,b} \otimes L_{a,b}(z) \in  \EEnd(\mathbb{C}^n) \otimes {\mathfrak A},$ $L_{a,b}(z) =\underset{p\in {\mathbb N} }{\sum}z^{-p} L^{(p)}_{a,b}\in {\mathfrak A},$ where ${\mathfrak A}$, the quantum algebra associated with the solution $R,$ is defined as the quotient of the free unital, associative ${\mathbb C}$-algebra, generated by indeterminates $\Big \{ L^{(p)}_{a,b}|\ a,b \in X,\ p\in {\mathbb N}\Big\}$ and relations 
\begin{equation}
R_{12}(z_1, z_2)\ L_1(z_1)\ L_2(z_2) = L_2(z_2)\ 
L_1(z_1)\  R_{12}(z_1,  z_2), \label{RTT}
\end{equation}
where $R_{12} =R \otimes  1_{\mathfrak A },$  
$L_{1}=\underset{{a,b \in X }}{\sum}e_{a,b}\otimes 1_n \otimes  L_{a,b},$ $L_{2}=\underset{a,b \in X}{\sum} 1_n \otimes  e_{a,b}\otimes  L_{a,b}$ ($1_n$ denotes the $n \times n$ identity matrix). 
\end{defn}

We first provide the FRT construction of the general dihedral quantum current algebra associated with the $R$-matrix of Lemma \ref{baxt}, together with its Hopf algebraic structure.
\begin{pro} \label{thaffine0}
Let $R(z)= {\cal P}( r +z^{-1} \mathcal{J}+  z^{-2}r^{-1})$ be the Baxterized solution of Lemma \ref{baxt}, (\ref{remrr}), where ${\cal P}$ is the permutation map and $r$ is the cubic dihedral quandle braid. Let also  $L^{-}(z)  := \underset{a,b\in X}{\sum} e_{a,b} \otimes L^{-}_{a,b}(z) \in  \EEnd(\mathbb{C}^3) \otimes {\mathfrak A}_3,$ where $L^{-}_{a,b}(z) =\underset{p\in {\mathbb N} }{\sum}z^{- p} L^{-(p)}_{a,b}\in {\mathfrak A}_3,$ such that
\begin{equation}
 R_{12}(zw^{-1})\
L^-_1(z)\ L^-_2(w)
=
L^-_2(w)\ L^-_1(z)\ R_{12}(zw^{-1}).
\label{RTTC0}
\end{equation}
Then, the associated quantum algebra (the general cubic dihedral quantum current algebra) $\mathfrak{A}_3$
is generated by indeterminates $L^{-(p)}_{a,b},$ $a,b \in X,$ $p \in {\mathbb N},$ subject to the relations presented 
in the following compact matrix form
\begin{equation}
\underset{0\leq j \leq 2 }{\sum}{\cal A}_j L_1^{- (n- j)} L_2^{- (m+ j)} =  \underset{0\leq j \leq 2 }{\sum}L_1^{-(m+j)} L_2^{- (n- j)} {\cal A}_j, \label{compact0}
\end{equation}
where $n, m\in {\mathbb Z}$ and $L^{- (-k)} =0,$  for $k\in {\mathbb N}^*$  and ${\cal A}_0 = r_{12},$ ${\cal A}_1 = {\cal J}_{12}$ and ${\cal A}_2 = r^{-1}_{12}.$ 
\end{pro}
\begin{proof} The proof follows directly from the form of the spectral $R$-matrix and the expansion of $L^-(z)$. Componentwise relations follow after substituting the explicit forms of $r$ and $r^{-1}$ and comparing terms in the power $z^{-k} w^{m}$, $k,m \in {\mathbb Z}$ expansion in (\ref{RTTC0}). Component relations are omitted here for brevity. The zero mode relations for instance are the familiar relations (\ref{qualg0}) after setting $L^{-(0)}_{a,b} =: t_{a,b},$ $a,b \in X,$ where $(X, \triangleright)$ in this particular case is the cubic dihedral quandle.
\end{proof}
The general FRT construction is formulated in terms of $L^-(z)$, whose coefficients, including the zeroth-order matrix $L^{-(0)}$, are generic. Due to the symmetric form of the RTT relations, an analogous general construction for $L^+(z)$ is immediate and need not be presented separately.
\begin{rem} \label{remcc}
A spectral RTT quantum algebra ${\mathfrak A}$ is also equipped with a coproduct $\Delta^{(N)}: {\mathfrak A} \to {\mathfrak A}^{ \otimes N} $ \cite{FRT, Drinfeld}, defined as follows.
For $L(z) = \underset{a, b \in X }{\sum} e_{a,b} \otimes L_{a,b}(z) \in \EEnd(\mathbb{C}^n) \otimes {\mathfrak A}$\footnote{We usually do not present the indices $3,\ldots, N+2$ in $T_{1;3\ldots N+2}$ and simply write $T_{1}.$},
\begin{equation}
{\mathrm T}_{1;3\ldots N+2}(z): = (\id \otimes \Delta^{(N)}) L(z) = L_{1N+2}(z) \ldots L_{14}(z) L_{13}(z).\nonumber
\end{equation}
${\mathrm T}$ satisfies relation (\ref{RTT}) (i.e. $\Delta^{(N)}$ is an algebra homomorphism; note $\Delta^{(2)} =: \Delta$) and is expressed as $(\id \otimes \Delta^{(N)}) L(z) = \underset{x,y \in X}{\sum} e_{x,y} \otimes \Delta^{(N)}(L_{x,y}(z)).$\\ Coassociativity implies $(\Delta^{(N-1)} \otimes \id)\Delta=(\id \otimes \Delta^{(N-1)}  )\Delta= \Delta^{(N)}.$
\end{rem}

\begin{pro} \label{hopf0} Let $\mathfrak{A}_3$ be the general cubic dihedral quantum current algebra introduced in Proposition \ref{thaffine0}, generated by the elements $L_{a,b}^{-(p)},$ $a,b\in X,\ p\in\mathbb N,$ subject to relations (\ref{compact0}). Assume that $L^-(z)$ and its auxiliary-space transpose $L^{-t}(z)$ are invertible in the corresponding matrix algebra over $\mathfrak A_3.$ 
Then $(\mathfrak A_3,\Delta,\epsilon,s)$ is a Hopf algebra with:
\begin{enumerate}

\item Coproduct:
$
{
\Delta(L_{a,b}^{-(p)})
=
\underset{c\in X}{\sum}\underset{0\leq k \leq p}{\sum}
L_{c,b}^{-(k)}
\otimes
L_{a,c}^{-(p-k)}.
}
$
\item Counit:
${
\epsilon(L_{a,b}^{-(p)})
=
\delta_{p,0}\delta_{a,b}.
}$

\item Antipode:
$
\underset{c\in X}{\sum}\underset{0\leq k \leq p}{\sum}
s\left(L_{c,b}^{-(k)}\right)
L_{a,c}^{-(p-k)}
=
\underset{c\in X}{\sum}\underset{0\leq k \leq p}{\sum}
L_{c,b}^{-(k)}
s\left(L_{a,c}^{-(p-k)}\right)
=
\delta_{p,0}\delta_{a,b}1_{\mathfrak A_3}.$

\end{enumerate}
\end{pro}
\begin{proof} We apply the Hopf algebra axioms.
\begin{enumerate}
\item The coproduct follows from Remark \ref{remcc}. In particular, the matrix
$T^-_{1;34}(z)=L^-_{14}(z)L^-_{13}(z)$
satisfies the RTT relation. Consequently, $\Delta$ is an algebra homomorphism, 
and comparing coefficients of $z^{-p}$ yields the stated coproduct. 
Coassociativity follows from associativity of the threefold matrix product.

\item The counit axioms
$(\epsilon\otimes\mathrm{id})\Delta
=
(\mathrm{id}\otimes\epsilon)\Delta
=
\mathrm{id}$
give
$\epsilon(L_{a,b}^{-(0)})=\delta_{a,b},
~
\epsilon(L_{a,b}^{-(p)})=0,~ p\geq1.$
This is compatible with the RTT relations.

\item Finally, the antipode axioms
$m(s\otimes\mathrm{id})\Delta(x)
=m(\mathrm{id}\otimes s)\Delta(x)
= \epsilon(x)1_{\mathfrak A_3}$
yield the two identities in part (3).
\qedhere
\end{enumerate}
\end{proof}
The Hopf maps of Proposition \ref{hopf0} are expressed in matrix form as 
$(\mathrm{id}\otimes\Delta)L^-(z)
=
L^-_{13}(z)L^-_{12}(z),$
$~(\mathrm{id}\otimes\epsilon)L^-(z)=1_3,$ 
and
${
(\mathrm{id}\otimes s)L^{-t}(z)
=
\bigl(L^{-t}(z)\bigr)^{-1}.
}$
Under the inverse-matrix assumption, the coefficients of this inverse determine the antipode recursively, and the resulting algebra antihomomorphism satisfies the required  identities. 
For $p=0,$ the antipode relations become
$\underset{c\in X}{\sum}
s\left(L_{c,b}^{-(0)}\right)L_{a,c}^{-(0)}
=
\sum_{c\in X}
L_{c,b}^{-(0)}s\left(L_{a,c}^{-(0)}\right)
=
\delta_{a,b}1_{\mathfrak A_3}.$ Setting $L_{a,b}^{-(0)}= t_{a,b},$ these reproduce the antipode relations of Proposition \ref{AA}.
Thus the general current Hopf structure extends the finite FRT Hopf structure consistently.

\begin{rem}(Inverse RTT relation and the antipode.) From Proposition \ref{hopf0}, let \(L_i=L_i^-(z_i)\) and $R=R_{12}(z_1z_2^{-1}),$ $i\in \{1,2\},$ $z_1:=z,\ z_2 :=w$. It follows immediately from the RTT relation that
$
RL_2^{-1}L_1^{-1}=L_1^{-1}L_2^{-1}R.
$ Let  also \(M_i=L_i^{t_i}\) and \(\hat R=R^{t_1t_2} \propto R^{-1}\). Transposition in both auxiliary spaces leads to
$
M_1M_2\hat R=\hat R M_2M_1,
$
and consequently
\[
M_2^{-1}M_1^{-1}\hat R
=\hat R M_1^{-1}M_2^{-1} \Rightarrow RM_2^{-1}M_1^{-1} = M_1^{-1}M_2^{-1} R.
\]
The latter relation confirms that the antipode action
$(\mathrm{id}\otimes s)L^{-t}(z)
=\big(L^{-t}(z)\big)^{-1}$
extends consistently as an algebra antihomomorphism.  
\end{rem}

Henceforth, we focus on the RTT presentation with diagonal-type zero mode $L^{(0)}$, which yields special dihedral current algebras associated with the $R$-matrix of Lemma \ref{baxt}. The zero modes of the special current algebras recover the underlying dihedral quandle algebra by imposing extra orthogonality conditions.
\begin{thm} \label{thaffine}
Let $R(z)\in \EEnd(({\mathbb{C}^3})^{\otimes 2})$ be the Baxterized solution of Lemma \ref{baxt}, (\ref{remrr}). Let also  $L^{\pm}(z)  := \underset{a,b\in X}{\sum} e_{a,b} \otimes L^{\pm}_{a,b}(z) \in  \EEnd(\mathbb{C}^3) \otimes {\mathfrak D}_3,$ where $L^{\pm}_{a,b}(z) =\underset{p\in {\mathbb N} }{\sum}z^{\pm p} L^{\pm(p)}_{a,b}\in {\mathfrak D}_3,$ such that 
\begin{equation}
 R_{12}(zw^{-1})\
L^\epsilon_1(z)\ L^\eta_2(w)
=
L^\eta_2(w)\ L^\epsilon_1(z)\ R_{12}(zw^{-1}),
\quad
\epsilon,\eta\in\{+,-\}.
\label{RTTC}
\end{equation}
Consider in particular, $L^{-(0)} = \underset{a \in X}{\sum}e_{a,a} \otimes q_a$ and $ L^{+(0)} = \underset{a,b \in X}{\sum} e_{a\triangleright b,b} \otimes h_{a},$ such that $q_a \in \mathfrak{D}_{3}$ are invertible.
Then, the associated quantum algebra (the cubic dihedral quantum current algebra) $\mathfrak{D}_3$
is generated by indeterminates $L^{\pm(p)}_{a,b},$ $a,b \in X,$ $p \in {\mathbb N},$ subject to the relations presented in the  compact matrix form for all four choices $\epsilon, \eta \in \{+,-\}$:
\begin{equation}
\underset{0\leq j \leq 2 }{\sum}{\cal A}_j L_1^{\epsilon (n+\epsilon j)} L_2^{\eta (m-\eta j)} =  \underset{0\leq j \leq 2 }{\sum}L_1^{\eta (m-\eta j)} L_2^{\epsilon (n+\epsilon j)} {\cal A}_j, \label{compact}
\end{equation}
where $n, m\in {\mathbb Z}$ and $L^{\pm (-k)} =0,$  for $k\in {\mathbb N}^*$  and ${\cal A}_0 = r_{12},$ ${\cal A}_1 = {\cal J}_{12}$ and ${\cal A}_2 = r^{-1}_{12}.$ 

For generic values of $m,n\in {\mathbb Z}$, equations (\ref{compact}) provide all component-wise algebraic relations, the first non-trivial families of which are presented below. Specifically, the relations involving the generators $L^{\pm(p)}_{a,b},$ $a,b \in X,$  $p\in \{0,1,2\},$ are given by
\begin{eqnarray}
q_a q_b = q_b  q_{b \triangleright a}, \quad  h_a h_b =h_bh_{b\triangleright a}, \quad q_b  h_{b\triangleright a} = h_a q_b, \label{qualg2}
\end{eqnarray}
for the zero-order generators, and
\begin{eqnarray}\label{pos_neg_mix}
&& q_aL_{rs}^{\epsilon(p)}
   =L_{a\tri r,\,a\tri s}^{\epsilon(p)}q_a,\quad
 h_aL_{rs}^{\epsilon(p)}
   =L_{rs}^{\epsilon(p)}h_{[r,a,s]}.  \label{+0}\\
&&  L_{jk}^{+(1)}L_{j\tri i,l}^{+(1)}
  -L_{i,k\tri l}^{+(1)}L_{jk}^{+(1)}
 +L_{ik}^{+(2)}h_{j\tri l}
  -L_{i\tri j,k}^{+(2)}h_{i\tri l}
 -h_{i\tri k}L_{jl}^{+(2)}
  +h_{i\tri l}L_{j,l\tri k}^{+(2)}=0, \label{++}\\
 &&L_{jk}^{-(1)}L_{j\tri i,l}^{-(1)}
  -L_{i,k\tri l}^{-(1)}L_{jk}^{-(1)}
 +\delta_{ik}q_iL_{jl}^{-(2)}
  -\delta_{i\tri j,k}q_{i\tri j}L_{il}^{-(2)}
 -\delta_{jl}L_{ik}^{-(2)}q_j
  +\delta_{j,l\tri k}L_{il}^{-(2)}q_j=0. \label{--}
 \\
 &&
 L_{jk}^{-(1)}L_{j\tri i,l}^{+(1)}
  -L_{i,k\tri l}^{+(1)}L_{jk}^{-(1)}
 =\delta_{jl}h_{i\tri k}q_j
   -\delta_{j,l\tri k}h_{i\tri l}q_j
 -\delta_{ik}q_i h_{j\tri l}
   +\delta_{i\tri j,k}q_{i\tri j}h_{i\tri l}. \label{+-}
\end{eqnarray}

\end{thm}
\begin{proof} 
The four families of relations emerge directly from the RTT relation (\ref{RTTC}) and the form of the chosen $R$-matrix.  We observe also that the two mixed equations are equivalent by the unitarity relation (\ref{cross}). Moreover, it is important for the proof to note that for the cubic dihedral quandle, for all  $a\in X= {\mathbb Z}_3,$ $3a = a+a+a =0,$ which leads to $2a =-a$ and hence for all $a,b \in X,$  $2a-b = -a-b.$ Then, 
$L^{+(0)} = \underset{a,b\in X}{\sum} e_{a,b} \otimes h_{-a-b}.$

The zero mode relations from (\ref{compact}) lead to (\ref{qualg2}). Specifically, let $r^{\pm} = r^{\pm 1},$ then  the zero mode relations are compactly expressed as:
\begin{equation}
r^{-\epsilon}_{12}L^{\epsilon(0)}_{1} L^{\eta(0)}_{2}= L^{\eta(0)}_{1} L^{\epsilon(0)}_{2} r^{-\epsilon}_{12},~~~\epsilon, \eta \in \{+,-\}, \nonumber
\end{equation}
and in turn yield relations (\ref{qualg2}). Also, the following relations hold for $p \in {\mathbb N}^*$
\begin{equation}
r_{12}^{\mp 1} L_1^{\pm(0)} L_2^{\pm(p)}= L_1^{\pm(p)} L_2^{\pm(0)} r^{\mp}_{12}, ~~~r^{\mp 1}_{12} L_1^{\pm (p)} L_2^{\mp (0)} =L_1^{\mp(0)} L_2^{\pm (p)}r^{\mp 1}_{12}, \label{pp}
\end{equation}
and yield, in components, relations (\ref{+0}), where
we recall  the abelian heap operation
$[r,a,s]=r-a+s,$ for all $a,r,s \in X.$

We also provide the explicit relations at the next level that involve the generators $L^{\pm(p)}_{a,b},$ $a,b \in X,$  $p\in \{0,1,2\}.$ Specifically, from (\ref{compact}) for $ n=m =1$ and recalling (\ref{pp}) we obtain
\begin{equation}
r_{12} L_1^{\pm(1)} L_2^{\pm(1)} +{\cal J}^{-}L_1^{\pm(1\pm 1)}L_2^{\pm(1\mp1)}= L_1^{\pm(1)} L_2^{\pm(1)} r_{12}+ L_1^{\pm(1\mp1)} L_2^{\pm(1\pm 1)} {\cal J}^{-}, \nonumber
\end{equation}
where ${\cal J}^{-} = 1 - r^{-1}.$ These relations
lead to (\ref{++})-(\ref{--}), whereas (\ref{+-}) follows from (\ref{compact}) with $\epsilon=-,\ \eta=+$ and $n=m=1$.

Higher-order component-wise relations follow directly from (\ref{compact}), but are omitted here for brevity.
\end{proof}

\begin{rem} \label{rembig}

$ $

\begin{enumerate}
\item Note that the algebra generated by the elements $\Big\{ h_a,\ q^{\pm 1}_a\mid  a \in X \Big \}$  and relations (\ref{qualg2}) has as a quotient the dihedral quandle algebra associated with $(X,\triangleright)$ and relations (\ref{qualg}). The dihedral quandle algebra is obtained from (\ref{qualg2}) if we further impose orthogonality conditions on $h_a,$ i.e. $h_a h_b =0,$ for $a,b \in X,$ $a\neq b.$ 
If we consider in general any matrix $r$ being a rack braid solution, i.e. $(X, \triangleright)$ is a rack then relation  $~ r^{-1}_{12}L_1^{+(0)} L_2^{+(0)}= L_1^{+(0)}L_2^{+(0)}r^{-1}_{12}$ leads to:
\begin{equation}
\sum_{z,\hat \xi,a,b \in X} e_{z\triangleright b,a} \otimes e_{\hat \xi\triangleright(b\triangleright a),b} \otimes h_z h_{\hat \xi} = \sum_{z,\xi,a,b \in X} e_{z\triangleright b,a} \otimes e_{(z\triangleright b) \triangleright (\xi\triangleright a),b} \otimes h_{\xi} h_{z}. \label{ortho}
\end{equation}
A sufficient condition for the two expressions above to coincide is $h_zh_\xi=0$ for $z\ne\xi$. Indeed, only the terms with $\hat\xi=\xi=z$ survive and the equality follows by self-distributivity.
For the abelian core quandle however the two expressions coincide if we set $\hat \xi = z \triangleright \xi,$ so in this case the orthogonality conditions need not be imposed.

\item Note that the matrices $L^+(z)$ and $L^-(z)$ define the positive and negative current subalgebras $\mathfrak{D}^+_3$ and $\mathfrak{D}_3^-$. 
The full cubic-dihedral quantum  current algebra is generated by the two current sectors: 
$\mathfrak{D}_3=\langle \mathfrak{D}_3^+, \mathfrak{D}_3^- \rangle .$ 
The evaluation representation for the dihedral  quantum current algebra is given by $\rho_w: \mathfrak{D}_3 \to \EEnd({\mathbb C}^3),$ $w\in{\mathbb C}^*,$ such that 
\begin{equation}
(\id \otimes \rho_w)L^{-}(z) = R(zw^{-1}), ~~~(\id \otimes \rho_w)L^{+}(z) = (zw^{-1})^2R(zw^{-1})
\label{repf}
\end{equation}
and specifically $\rho_w(h_a) = e_{a,a}$ and $\rho_w(q_a)= \underset{b\in X}{\sum} e_{b, a\triangleright b} =: \mathfrak{q}_a.$
This is indeed an RTT algebra representation because equation (\ref{RTTC}) reduces to the Yang-Baxter equation via  (\ref{repf}).
\end{enumerate}
\end{rem}
Henceforth we will keep the orthogonality condition for $h_a,$ and also consider $\underset{a\in X}{\sum} h_a =  1_{\mathfrak{D}_3},$ where $1_{\mathfrak{D}_3}$ is the unit element of the quantum algebra (recall also Lemma \ref{lemmac}).

\begin{cor} \label{A-}
Let $\mathfrak{D}_3^-$ be the unital ${\mathbb C}$-algebra generated by $ \big \{q_a^{\pm 1},\ L_{a,b}^{-(p)}\mid a,b\in X, p\in {\mathbb N}^* \big \}$ 
and relations given by Theorem \ref{thaffine}. Then, the quadruple $(\mathfrak{D}^-_3, \Delta, \epsilon, s)$ is a Hopf algebra with
\begin{enumerate}
\item a coproduct: $\Delta: \mathfrak{D}_3^- \to \mathfrak{D}_3^-  \otimes  \mathfrak{D}_3^-,$ 
such that $\Delta(q^{\pm 1}_a) = q^{\pm 1}_a \otimes q^{\pm 1}_a$ and 
$ \Delta(L^{-(p)}_{a,b})= \underset{c\in X}{\sum} \underset{0\leq s\leq p}{\sum} L^{-(s)}_{c,b}\otimes L^{-(p-s)}_{a,c},$ 
for all $a,b \in X, $ $p\in {\mathbb N}^*.$

\item counit: $\epsilon: \mathfrak{D}_3^- \to {\mathbb C},$ such that $\epsilon(q_a^{\pm 1}) =1$ 
and $\epsilon(L^{-(p)}_{a,b}) =0$ for all $a,b \in X,$ $p\in {\mathbb N}^*.$

\item antipode: $s: \mathfrak{D}_3^- \to\mathfrak{D}_3^-, $ such that $s(q_{a}^{\pm 1}) = q_a^{\mp 1}$ and\\ $\underset{c\in X}{\sum} \underset{0\leq s\leq p}{\sum} s(L^{-(s)}_{c,b}) L^{-(p-s)}_{a,c} =\underset{c\in X}{\sum} \underset{0\leq s\leq p}{\sum} L^{-(s)}_{c,b} s(L^{-(p-s)}_{a,c}) =0. $
\end{enumerate}
\end{cor}
\begin{proof} This is a consequence of Propositions \ref{thaffine0} and \ref{hopf0} after choosing $L^{-(0)} = \underset{a\in X}{\sum} e_{a,a} \otimes q_a.$
\begin{enumerate}
\item 
The coproducts for the first few orders of $L^{-(p)}_{a,b},$ $p \in {\mathbb N}$ ($L^{-(0)}_{a,b} = \delta_{a,b} q_a$) are given by
\begin{enumerate}
\item $p=0,$ $\Delta(q^{\pm 1}_a) = q_a^{\pm 1} \otimes q_a^{\pm 1}$
\item $p=1,$ $\Delta(L^{-(1)}_{a,b}) = q_b \otimes L^{-(1)}_{a,b} + L^{-(1)}_{a,b} \otimes q_a $
\item $p=2,$  $\Delta(L^{-(2)}_{a,b}) = q_b \otimes L^{-(2)}_{a,b} + L^{-(2)}_{a,b} \otimes q_a  + 
\underset{c\in X}{\sum} L^{-(1)}_{c,b} \otimes L^{-(1)}_{a,c},$\\
$\ldots$

\end{enumerate}

\item The counit: $\epsilon(q_a^{\pm 1}) =1$ and $\epsilon(L^{-(p)}_{a,b}  ) =0,$ for all $a,b \in X,$ $p\in {\mathbb N}^*.$

\item  We now compute the antipode for the first few orders: 
\begin{enumerate}
    \item $p=0,$ $s(q_a^{\pm 1}) = q_a^{\mp 1},$
    \item $p=1,$ $s( L^{-(1)}_{a,b} ) = -q_b^{-1} L^{-(1)}_{a,b} q_a^{-1}$
    \item $p=2,$ $s( L^{-(2)}_{a,b} ) = -q_b^{-1} L^{-(2)}_{a,b} q_a^{-1} +\underset{c\in X}{\sum}q_{b}^{-1} L^{-(1)}_{c,b} q_c^{-1} L^{-(1)}_{a,c} q_a^{-1}$
    \\
    $\ldots$\\
    We may then derive recursively the antipodes of $L^{-(p)}$ for $p>2.$   \qedhere  
\end{enumerate}

\end{enumerate}
\end{proof}
\begin{rem} \label{remcd}
Notice that the binary coproduct emerging from the RTT
formulation does not define an algebra homomorphism for
$\mathfrak{D}_3^+$. Indeed, recall from Remark \ref{rembig} (2) that 
($\mathfrak{q}_a^{-1} = \mathfrak{q}_a^T,$ $^T$ denotes transposition)
$
~L^{+(0)}=\sum_{a\in X}\mathfrak{q}^{-1}_a\otimes h_a,\quad
\mathfrak{q}^{-1}_a:=\underset{b\in X}{\sum}e_{a\triangleright b,b}.
$
Then,
\[
L_{13}^{+(0)}L_{12}^{+(0)}
=\sum_{a,b\in X}\mathfrak{q}^{-1}_b\mathfrak{q}^{-1}_a\otimes h_a\otimes h_b \neq  (\id \otimes \Delta)L^{+(0)},
\]
where
$
~\mathfrak{q}^{-1}_b\mathfrak{q}^{-1}_a=\underset{c\in X}\sum e_{2(b-a)+c,c}.
$
Thus, there exists no binary operation $\cdot :X\times X\to X$ such that $\mathfrak{q}_a\mathfrak{q}_b=\mathfrak{q}_{a\cdot b}$ (recall also Theorem \ref{basica1}).  On the other hand we observe that
$~\mathfrak{q}^{-1}_c\mathfrak{q}^{-1}_b\mathfrak{q}^{-1}_a=\mathfrak{q}^{-1}_{[a,b,c]},
$
where $[a,b,c]=a-b+c$ is precisely the abelian heap
operation.  Then, 
\begin{equation}
T^{+(0)}_{1,234} := L^{+(0)}_{14}L^{+(0)}_{13}L^{+(0)}_{12} = \sum_{a,b,c \in X}\mathfrak{q^{-1}_{[a,b,c]}} \otimes h_a \otimes h_b \otimes h_c = (\id \otimes \mathscr{T})L^{+(0)} \nonumber
\end{equation}
where $\mathscr{T}: \mathfrak{D}_3 \to \mathfrak{D}_3^{\otimes 3},$ such that $\mathscr{T}(h_s) = \underset{\underset{[a,b,c] =s}{a,b,c \in X}}{\sum} h_a \otimes h_b \otimes h_c,$ note $[a,b,c] = [c,b,a].$ 
This naturally motivates the introduction
of a ternary coproduct, as described in the subsequent
theorem.

\end{rem}

\begin{thm} \label{A+}
Let $\mathfrak{D}_3$ be the unital ${\mathbb C}$-algebra generated by $\big \{h_a,\ q_a^{\pm 1},\ L_{a,b}^{\pm(p)}\mid a,b\in X, p\in {\mathbb N}^* \big \}$ and relations given by Theorem \ref{thaffine}, and in particular $h_a h_b = \delta_{a,b}h_a.$ 
Then,  $(\mathfrak{D}_3, \mathscr{T} )$ is a non-counital ternary bialgebra, with
a ternary coproduct: $\mathscr{T}: \mathfrak{D}_3 \to \mathfrak{D}_3^{\otimes 3},$ 
such that $\mathscr{T}(h_s) = \underset{\underset{[a,b,c] = s}{a,b,c \in X}}{\sum}h_a \otimes h_b \otimes h_c,$ $\mathscr{T}(q_a) =q_a \otimes q_a \otimes q_a,$ and 
$ \mathscr{T}(L^{\pm(p)}_{a,b})= \underset{c,d\in X}{\sum} \underset{\underset{p_1+p_2+p_3 =p}{p_1,p_2,p_3 \in {\mathbb N}}}{\sum} L^{\pm(p_1)}_{d,b} \otimes L^{\pm(p_2)}_{c,d}\otimes L^{\pm(p_3)}_{a,c},$ 
for $a,b,s \in X, $ $p\in {\mathbb N}^*.$
\end{thm}
\begin{proof} From Remarks \ref{remcc} and \ref{remcd} we extract that $\mathscr{T}: \mathfrak{D}_3 \to \mathfrak{D}_3^{\otimes 3}$ is a unital algebra homomorphism for $\mathfrak{D}_3.$
Indeed, 
\begin{equation}
T^{\pm}_{1,234}(z) := L^{\pm}_{14}(z)L^{\pm}_{13}(z)L^{\pm}_{12}(z) = (\id \otimes \mathscr{T})L^{\pm}(z). \label{dd}
\end{equation} We also recall from Theorem \ref{thaffine} that, 
$L^{\pm}(z) = \underset{p \in \mathbb{N}}{\sum}z^{\pm p} L^{\pm(p)}= \underset{a,b \in X}{\sum}\underset{p\in {\mathbb N}}{\sum} e_{a,b} \otimes z^{\pm p}L_{a,b}^{\pm(p)}$ and specifically
$L^{+(0)} = \underset{a\in X}{\sum} \mathfrak{q_a}^{-1}\otimes h_{a},$ $~L^{-(0)} = \underset{a\in X}{\sum} e_{a,a} \otimes q_a,$ where $\mathfrak{q}_a = \underset{b\in X}{\sum} e_{b, a \triangleright b}.$

It then immediately follows that,
$\mathscr{T}(L^{\pm(p)}_{a,b})= \underset{c,d\in X}{\sum} \underset{\underset{p_1+p_2+p_3 =p}{p_1,p_2,p_3 \in {\mathbb N}}}{\sum} L^{\pm(p_1)}_{d,b} \otimes L^{\pm(p_2)}_{c,d}\otimes L^{\pm(p_3)}_{a,c},~~~p \in {\mathbb N}.$ 
For $p=0$ in particular,  $\mathscr{T}(q_s) = q_s^{\otimes 3}$ and 
$\mathscr{T}(h_s) = \underset{\underset{[a,b,c] =s}{a,b,c \in X}}{\sum} h_a \otimes h_b \otimes h_c,$
for all $~s \in X$ (see Remark \ref{remcd}).

We write down as examples the explicit expressions of the ternary coproducts for the first order elements of the $z^{\pm 1}$-expansions:\\
$\mathscr{T}(L_{a,b}^{+(1)})=\underset{c,d\in X}{\sum} \Big(
h_{-d-b}\otimes h_{-c-d}\otimes L_{a,c}^{+(1)}
+h_{-d-b}\otimes L_{c,d}^{+(1)}\otimes h_{-a-c}
+L_{d,b}^{+(1)}\otimes h_{-c-d}\otimes h_{-a-c}
\Big).
$\\ 
$\mathscr{T}(L_{a,b}^{-(1)}) = q_b \otimes q_b \otimes L^{-(1)}_{a,b} +  q_b \otimes L^{-(1)}_{a,b} \otimes q_a + L^{-(1)}_{a,b} \otimes q_a \otimes q_a.$

Moreover, it follows immediately from the definition of $\mathscr{T}$ (see also (\ref{dd})) that ternary coassociativity holds
$$(\id \otimes \id \otimes \mathscr{T})\mathscr{T}(x) = ( \id \otimes \mathscr{T}\otimes \id)\mathscr{T}(x)  = (\mathscr{T} \otimes \id \otimes \id)\mathscr{T}(x), ~~ x\in \mathfrak{D}_3. $$

Hence, $(\mathfrak{D}_3, \mathscr{T})$ is a non-counital ternary bialgebra.
\end{proof}
 The preceding results demonstrate the economy of the RTT formalism. The formulas $(\id\otimes\Delta)L^{-}(z) =L^{-}_{13}(z)L^{-}_{12}(z)$ and $(\id\otimes \mathscr{T})L^{\pm}(z) =L^{\pm}_{14}(z)L^{\pm}_{13}(z)L^{\pm}_{12}(z)$ provide respectively the binary and ternary coproducts as algebra homomorphisms directly from the RTT relations. In the binary case, once the coproduct is fixed, the counit and antipode, if they exist, are uniquely determined by the Hopf algebra axioms, expressed compactly as $(\id\otimes\epsilon)L^{-}(z)=1_n,$ $ (\id\otimes s)L^{-t}(z)=(L^{-t}(z))^{-1},$ where $L^{-t}(z) = \underset{a,b \in X}{\sum} e_{a,b}  \otimes L_{b,a}^{-}(z)$  and ${1}_n$ denotes the $n$-dimensional identity matrix (in the present setting, $n=3$). The corresponding component expressions, giving the counit for the elements $L^{-(p)}_{a,b}$ and the recursive formulas for $s\bigl(L_{a,b}^{-(p)}\bigr)$, are given in Corollary~\ref{A-}. 
 
 The same RTT construction yields the ternary algebra homomorphism, while the interesting feature of the full current algebra $\mathfrak{D}_{3}$ is that its positive zero modes close naturally under the ternary coproduct induced by the abelian heap operation, rather than under the ordinary binary coproduct.  Also, note that $
\left.\mathscr T\right|_{\mathfrak D_3^-}
=(\Delta\otimes\mathrm{id})\Delta
=(\mathrm{id}\otimes\Delta)\Delta.
$

In the following corollary, intertwining relations between $L^{\pm}$ and the  quantum  current algebra coproducts are derived consistently via the RTT relations (\ref{RTTC}).
\begin{cor} \label{inte}
Let $L^{\pm}(z) = \underset{a,b\in X} {\sum} \underset{p\in {\mathbb N}}{\sum} e_{a,b} \otimes z^{\pm p}L^{\pm(p)}_{a,b} \in \EEnd({\mathbb{C}^3) \otimes \mathfrak{D}_3}$ (as introduced in Theorem \ref{thaffine}), and $\rho_w: \mathfrak{D}_3 \to \EEnd(\mathbb{C}^3)$ be the evaluation representation introduced in Remark \ref{rembig}. Also let $\Delta^{(op)} = \tau\circ \Delta,$ $\mathscr{T}_{21}=\tau_{12}\circ\mathscr{T},~
\mathscr{T}_{32}=\tau_{23}\circ \mathscr{T},$ where $\tau: \mathfrak{D}_3 \otimes \mathfrak{D}_3\to \mathfrak{D}_3 \otimes \mathfrak{D}_3$ is the flip map, and recall the binary $\Delta: \mathfrak{D}_3^- \to  \mathfrak{D}_3^- \otimes  \mathfrak{D}_3^-$ and ternary $\mathscr{T}: \mathfrak{D}_3 \to  \mathfrak{D}_3 \otimes  \mathfrak{D}_3 \otimes \mathfrak{D}_3 $ coproducts introduced in Corollary \ref{A-} and Theorem \ref{A+}. Then the following intertwining relations hold:
\begin{enumerate}
\item $(\rho_w \otimes \id)\Delta^{(op)}(L^{-(p)}_{a,b})\ L^{\pm}(w)= L^{\pm}(w)\ (\rho_w \otimes \id)\Delta(L^{-(p)}_{a,b}),$ 
for all $a,b \in X,$ $p \in \mathbb {N}.$

\item 
$(\rho_w\otimes\mathrm{id}\otimes\mathrm{id})
\mathscr{T}_{21}(L^{\pm(p)}_{a,b})\ L_{12}^{\pm}(w)
=L_{12}^{\pm}(w)\
(\rho_w\otimes\mathrm{id}\otimes\mathrm{id})\mathscr{T}(L^{\pm(p)}_{a,b}) 
$ and\\
$
(\mathrm{id}\otimes\rho_w\otimes\mathrm{id})
\mathscr{T}_{32}(L^{\pm(p)}_{a,b})\ L_{23}^{\pm}(w)
=L_{23}^{\pm}(w)\
(\mathrm{id}\otimes\rho_w\otimes\mathrm{id})\mathscr{T}(L^{\pm(p)}_{a,b})
$ for all $a,b \in X,$ $p \in \mathbb {N}.$
\end{enumerate}
\end{cor}
\begin{proof} The proof is primarily based on the RTT relations (\ref{RTTC}).

\begin{enumerate}
    \item We first recall from Remark \ref{rembig} (2), $(\id \otimes \rho_w)L^-(z) = R(zw^{-1}),$ then 
    $$ L_{13}^-(z) R_{12}(zw^{-1}) = (\id \otimes \rho_w \otimes \id)(\id \otimes \Delta)L^-(z), ~~R_{12}(zw^{-1}) L_{13}^-(z)  = (\id \otimes \rho_w \otimes \id)(\id \otimes \Delta^{(op)})L^-(z) .$$ 
    Then, by means of (\ref{RTTC}) and recalling that $L^{-}(z) = \underset{p \in \mathbb{N}}{\sum}z^{-p} L^{-(p)}$ and $L^{-(p)} = \underset{a,b \in X}{\sum} e_{a,b} \otimes L^{-(p)}_{a,b}$  we arrive at the equations of part (1) of the Corollary.

    \item The proof of the second part goes along the same lines. Recall that
$(\mathrm{id}\otimes\mathscr T)L^\pm(z)
=L^\pm_{14}(z)L^\pm_{13}(z)L^\pm_{12}(z),
$
and 
$
(\mathrm{id}\otimes\rho_w)L^\pm(z)
=f_\pm(zw^{-1})R(zw^{-1}),$ where
$~f_-(u)=1,~ f_+(u)=u^2,
$ $u \in {\mathbb C}.$
Then,
\[
\begin{aligned}
&(\mathrm{id}\otimes\rho_w\otimes\mathrm{id}\otimes\mathrm{id})
(\mathrm{id}\otimes\mathscr T)L^\pm(z)
=f_\pm(zw^{-1})L^\pm_{14}(z)L^\pm_{13}(z)R_{12}(zw^{-1}),\\
&(\mathrm{id}\otimes\rho_w\otimes\mathrm{id}\otimes\mathrm{id})
(\mathrm{id}\otimes\mathscr T_{21})L^\pm(z)
=f_\pm(zw^{-1})L^\pm_{14}(z)R_{12}(zw^{-1})L^\pm_{13}(z).
\end{aligned}
\]
The RTT relation, together with $
\big [L^\pm_{14}(z),\ L^\pm_{23}(w)\big ]=0, $ gives the first identity. Similarly,
\[
\begin{aligned}
&(\mathrm{id}\otimes\mathrm{id}\otimes\rho_w\otimes\mathrm{id})
(\mathrm{id}\otimes\mathscr T)L^\pm(z)
=f_\pm(zw^{-1})L^\pm_{14}(z)R_{13}(zw^{-1})L^\pm_{12}(z),\\
&(\mathrm{id}\otimes\mathrm{id}\otimes\rho_w\otimes\mathrm{id})
(\mathrm{id}\otimes\mathscr T_{32})L^\pm(z)
=f_\pm(zw^{-1})R_{13}(zw^{-1})L^\pm_{14}(z)L^\pm_{12}(z).
\end{aligned}
\]
Via RTT on tensor factors $1,3,4$, and 
$
\big [L^\pm_{12}(z),\ L^\pm_{34}(w)\big ]=0,
$
we obtain the second ternary intertwining identity. 
\qedhere
\end{enumerate}
\end{proof}
Several questions remain open, with the most pressing one being the study of the representation theory of the quantum algebras introduced here. Some representation-theoretic results for the related dihedral quantum doubles and their applications to quantum integrable systems are already available \cite{links0, links, Doikoubraid, Finch1,Finch2}. Having constructed the quantum current algebra associated with the cubic dihedral quandle, a natural next step is to extend this construction to other quandles, especially Alexander quandles, and to investigate how the underlying quandle structure influences the corresponding representation theory. The comparison between quandles of odd and even cardinality is also particularly interesting.
Moreover, it remains an open question whether the heap mechanism developed here extends to Alexander quandles and more generally whether higher-arity operations on such quandles produce compatible higher-arity coproducts on their associated quantum current algebras.

The FRT formulation provides a unified framework for rack and quandle quantum algebras and their current extensions. Within this framework, the spectral decomposition of the braid and its Baxterized form organizes the RTT relations into spectral sectors, suggesting connections with Fomin–Kirillov-type algebras \cite{Andru, Farin} and their current analogues. 
These questions define a more general research programme to be pursued in future work.

\end{document}